\documentclass[11pt,letterpaper,reqno]{amsart}

\usepackage[T1]{fontenc}
\usepackage[utf8]{inputenc}
\usepackage{lmodern}
\usepackage{amsmath,amssymb,amsthm,mathtools,mathrsfs}
\usepackage[protrusion=true,expansion=false]{microtype}
\usepackage{enumitem}
\usepackage{array,booktabs}
\usepackage[hidelinks]{hyperref}
\allowdisplaybreaks
\numberwithin{equation}{section}

\newtheorem{theorem}{Theorem}[section]
\newtheorem{proposition}[theorem]{Proposition}
\newtheorem{lemma}[theorem]{Lemma}
\newtheorem{corollary}[theorem]{Corollary}

\theoremstyle{definition}

\theoremstyle{remark}
\newtheorem{remark}[theorem]{Remark}

\newcommand{\C}{\mathbb C}
\newcommand{\Q}{\mathbb Q}
\newcommand{\R}{\mathbb R}
\newcommand{\Z}{\mathbb Z}
\newcommand{\Hh}{\mathbb H}

\newcommand{\Mp}{\mathrm{Mp}_2(\Z)}
\newcommand{\CT}{\operatorname{CT}}

\newcommand{\Odd}{\operatorname{Odd}}
\newcommand{\pp}{\operatorname{pp}_{\infty}}
\newcommand{\dd}{\mathcal D}

\newcommand{\Aproj}{\mathsf A}
\newcommand{\Wr}{W}
\newcommand{\Jet}{\mathcal J}

\newcommand{\thetaodd}{\theta_{\mathrm{odd}}}

\newcommand{\Pcan}{\mathbf P^{\mathrm{can}}}

\title[Denominators and Rademacher formulas]
{Harmonic Maass lifts of $k$-ranks: denominators and Rademacher formulas}

\author{Seokho Jin}
\address{Department of Mathematics, Chung-Ang University, 84 Heukseok-ro, Dongjak-gu, Seoul 06974, Republic of Korea}
\email{archimed@cau.ac.kr}

\author{Sihun Jo}
\address{Department of Mathematics Education, Woosuk University, 443 Samnye-ro, Samnye-eup, Wanju-gun, Jeollabuk-do 55338, Republic of Korea}
\email{sihunjo@woosuk.ac.kr}

\subjclass[2020]{Primary 11F37, 11P82; Secondary 11F27, 11F30}
\keywords{$k$-ranks, harmonic Maass forms, Poincar\'e series, Rademacher series, Kloosterman sums, dyadic denominators}
\date{}
\hypersetup{
  pdftitle={Harmonic Maass lifts of k-ranks: denominators and Rademacher formulas},
  pdfauthor={Seokho Jin and Sihun Jo},
  pdfsubject={Calibrated Rademacher formulas and exact dyadic arithmetic of the k-rank family},
  pdfkeywords={Calibrated Rademacher formulas and exact dyadic arithmetic of the k-rank family}
}

\begin{document}

\begin{abstract}
Let $\ell=2k-1$ ($k\ge2$) and let $\mathcal G$ be the
canonical weight-$3/2$ harmonic Maass lift of the
modified $k$-rank divided by $2\pi i\sqrt{2/\ell}$.
The least common denominator $T_{\rm can}$ of its
holomorphic Fourier coefficients satisfies
$v_2(T_{\rm can})=e_\ell$, where
$e_{4a+1}=6a+v_2(a!)$ and $e_{4a+3}=6a+2+v_2(a!)$.
Reconstructions from symmetric
$\Phi\in\mathbb Z[\zeta,\zeta^{-1}][[q]]$
with $\Phi(1,q)=1$ have the same exponent and
pairwise $2$-integral differences, without modularity.
Among lifts of the same weight, type and shadow with
arbitrary finite principal parts, the minimum
denominator is $D_{\min}=24/\gcd(24,\ell-1)$.
For $m\ge1$, the congruence
$T_{\rm can}\mathcal G^+\equiv W\pmod m$
with integral weakly holomorphic $W$ of the same weight
and type is solvable precisely when
$m\mid T_{\rm can}/D_{\min}$.
Simultaneous attainment of the minimum denominator
and minimum complex pole depth is equivalent to the
vanishing of an explicit class in a finite abelian group.
Exact computation gives its vanishing for odd
$3\le\ell\le135$; the general case remains open.

Every modified even $k$-rank moment is a rational
affine-linear combination of finitely many normalized
Fourier coefficients of a Maass--Poincar\'e sum with
explicit principal part and convergent Rademacher
series for its positive coefficients.
No nonzero positive-order moment values are required
as input.
\end{abstract}

\maketitle

\begingroup
\small
\noindent\textbf{AI acknowledgement.}
OpenAI's ChatGPT was used for language and LaTeX editing, manuscript
organization, literature searches, and mathematical exploration, including
suggestions for possible approaches, arguments, and proofs. It was also used
to examine potential gaps and counterexamples.
The authors independently verified all statements, proofs, computations,
and references and take full responsibility for the originality, accuracy,
and integrity of the manuscript.
\par
\endgroup
\smallskip

\section{Introduction}
\label{sec:introduction}

We determine the exact $2$-primary denominator of the canonical $k$-rank
lift of \cite{JinJoKRTI}, the minimum denominator for its shadow, optimal
congruence moduli and the obstruction to attaining simultaneously the
minimum denominator and pole depth. We also obtain convergent Rademacher
formulas for all modified even moments.

\subsection{The canonical lift}
\label{sec:intro-canonical}
Fix an integer $k\ge2$, $\ell=2k-1$, $d=k-1$ and $\tau=u+iv\in\Hh$ (the upper
half-plane). Write $q=e^{2\pi i\tau}$, $P=(q;q)_\infty=\prod_{n\ge1}(1-q^n)$ and $[x^r]$ for coefficient extraction.
Following \cite{JinJo} (see \cite[\S1]{JinJoKRTI}), assign modified rank zero
to partitions with fewer than $d$ successive Durfee squares and Garvan's
$k$-rank \cite{Garvan1994} otherwise; this is Dyson's rank for $k=2$. For its generating function \eqref{eq:intro-modified-input},
write $\widetilde N_k(m,N)=[q^N\zeta^m]R_k(\zeta;q)$ and
$\mu_{2j,k}(N)=\sum_m m^{2j}\widetilde N_k(m,N)$ ($m^0=1$),
$\mu_{2j,k}(q)=\sum_{N\ge0}\mu_{2j,k}(N)q^N$.
The positive even moments agree with Garvan's for $k\ge3$
\cite[Proposition~2.2]{JinJoKRTI}. For the normalized Eisenstein series
$E_2$ and formal $X$ put
\begin{equation}
 T_\ell=\frac{e^{\ell E_2X^2/24}PR_k(e^X;q)}{2\sinh(X/2)}
 =X^{-1}+\sum_{n\ge0}T_{\ell,n}X^{2n+1}.
 \label{eq:normalized-rank-Taylor-input}
\end{equation}
The pole follows from $PR_k(1;q)=1$.

For $1\le a\le d$ define
\begin{equation}
 \omega_a=(\ell-2a)/2,\qquad \alpha_a=\omega_a^2/(2\ell)\notin\Z,\quad
 0<\alpha_a<k,
 \label{eq:alpha-nonintegral}
\end{equation}
and the theta vector $\boldsymbol\Theta_\ell=(\Theta_{\ell,a})_{a=1}^d$ by
\[\Theta_{\ell,a}=-i\sum_{m\in\Z}(-1)^m q^{\frac{\ell}{2}(m-1/2+a/\ell)^2}.\]
It is a cusp form of weight $1/2$ and type $\sigma_\ell$ (specified in
Section~\ref{sec:theta-representation}) and leading terms $-iq^{\alpha_a}$.
The dual type $\sigma_\ell^\vee$ has exponents in $\Z-\alpha_a$.
For a smooth vector $F$ put
\[
 \Jet_{\ell,n}(F)=c_n\mathbf H_\ell^{\mathsf T}\dd_{3/2}^{[n]}F,\quad
 c_n=(-2\ell)^n/(2n+1)!,\quad
 \mathbf H_\ell=-i\sqrt{\ell/2}\boldsymbol\Theta_\ell,
\]
with the higher Serre derivatives \eqref{eq:higher-Serre-finite}.
Let $H_{3/2}^+(\sigma_\ell^\vee)$ denote harmonic Maass forms of dual
type and weight $3/2$, of at most exponential growth with cuspidal
shadow $\xi_{3/2}F=2iv^{3/2}\overline{\partial_{\bar\tau}F}$; $F^+$ denotes the holomorphic part.
The canonical lift $\mathbf G_\ell^{\mathrm A}$ is the unique member
with shadow $-\boldsymbol\Theta_\ell$ and
$\Jet_{\ell,n}((\mathbf G_\ell^{\mathrm A})^+/(2\pi i))=T_{\ell,n}$ for $n<d$
\cite[Theorem~5.2]{JinJoKRTI}. At all orders,
\begin{equation}
 \begin{aligned}
 T_{\ell,n}&=a_{n,\ell}^{\mathrm A}
 +\Jet_{\ell,n}((\mathbf G_\ell^{\mathrm A})^+/(2\pi i)),\\
 a_{n,\ell}^{\mathrm A}&\in M_{2n+2}\cap\Q[[q]],\qquad
 a_{n,\ell}^{\mathrm A}=0\quad(n<d).
 \end{aligned}\label{eq:normalized-canonical-decomposition}
\end{equation}
Here $M_w,S_w$ denote the level-one modular and cusp spaces,
and $M^!$ the weakly holomorphic space (allowing finite poles at the cusp).
The corrections are determined independently of the lift coefficients
and $a_{d,\ell}^{\mathrm A}\ne0$
\cite[Theorem~5.2, Corollary~5.3 and Theorems~5.5, 6.4]{JinJoKRTI}.
Normalize
\begin{equation}
 \mathcal G=\frac{\mathbf G_\ell^{\mathrm A}}{2\pi i\sqrt{2/\ell}},
 \qquad \mathcal G^+=(q^{-\alpha_a}g_{\ell,a}(q))_{a=1}^d,
 \label{pp:eq:G-q}
\end{equation}
where $\mathbf g_\ell=(g_{\ell,a}(q))_a\in\Q[[q]]^d$ has bounded
denominators \cite[Corollary~5.4]{JinJoKRTI}.
Since $\xi_{3/2}$ is antilinear,
$\xi_{3/2}\mathcal G=\boldsymbol\Theta_\ell/(2\pi i\sqrt{2/\ell})$.
Let $\mathcal I_\ell$ be the inverse of the first $d$ contractions
(Section~\ref{sec:theta-frame-inverse}).
For any admissible input
\begin{equation}
 \Phi\in\Z[\zeta,\zeta^{-1}][[q]],\quad
 \Phi(\zeta^{-1},q)=\Phi(\zeta,q),\quad \Phi(1,q)=1,
 \label{eq:dyadic-admissible-input}
\end{equation}
define, for $n\ge0$,
\[
 t_n^\Phi=[X^{2n+1}]\frac{e^{\ell E_2X^2/24}\Phi(e^X,q)}{2\sinh(X/2)},
 \quad F^\Phi=\mathcal I_\ell((t_n^\Phi)_{n<d}),
 \quad g_{\ell,a}^\Phi=\sqrt{\ell/2}\,q^{\alpha_a}F_a^\Phi .
\]
The normalized inverse preserves $\Q[[q]]^d$ and $q$-order; no modularity
is assumed for $\Phi$ or $F^\Phi$. Put
$\mathbf g_\ell^\Phi=(g_{\ell,a}^\Phi)_a$ and
$g_{\ell,a}^\Phi(m)=[q^m]g_{\ell,a}^\Phi$, zero for $m<0$.
The rank input
\begin{equation}
 \Phi_\ell^{\mathrm{rk}}=PR_k
 \label{eq:dyadic-rank-input}
\end{equation}
satisfies $\mathbf g_\ell^{\Phi_\ell^{\mathrm{rk}}}=\mathbf g_\ell$.
For the input $1$, write $\mathbf g_\ell^1$ and $V_{\ell,n}=t_n^1$.
By the initial gap $PR_k\equiv1\pmod{q^k}$
\cite[Lemma~2.3]{JinJoKRTI}, $\mathbf g_\ell\equiv\mathbf g_\ell^1\pmod{q^k}$.
Since $\alpha_a<k$, the principal part of $\mathcal G^+$ is that of
$(q^{-\alpha_a}g_{\ell,a}^1)_a$.

\subsection{Denominators, congruences and pole depth}
\label{sec:intro-denominator-congruences}
Rausch's integrality result \cite[Theorem~1.6]{Rausch} concerns scalar
logarithmic coordinates. Li and Schwagenscheidt
\cite[Theorem~1.1(2)]{LiSch} give lifts with small denominators but do
not impose the canonical Taylor identities. Our statements include
every holomorphic coefficient, including polar ones.
Normalize $v_2(2)=1$, $v_2(0)=+\infty$ and write $\Z_{(2)}$ for the
rationals with odd denominators. For rational Fourier coefficient vectors
$v_2(\mathbf f)=\inf_{a,\nu}v_2([q^\nu]f_a)$, over all component indices
and allowed exponents. Let $T_{\rm can}$ be the least positive
integer clearing $\mathcal G^+$.
By central-factorial inversion (Proposition~\ref{prop:dyadic-exact-interface}),
for all admissible $\Phi,\Psi$,
\[
 \mathbf g_\ell^\Phi-\mathbf g_\ell^\Psi\in\Z_{(2)}[[q]]^d,
 \qquad \mathbf g_\ell-\mathbf g_\ell^1\in q^k\Z[[q]]^d
\]
(Theorem~\ref{thm:dyadic-input-independence},
Corollary~\ref{cor:dyadic-integral-Appell-return} and the initial gap).
The second inclusion gives identical reduced denominators for the rank
and constant inputs in each coordinate.
For every admissible input the minimum coefficient valuation $-e_\ell$ is
attained at $g_{\ell,1}^\Phi(0)$, and $v_2(T_{\rm can})=e_\ell$, where
\[
 e_{4a+1}=6a+v_2(a!),\qquad e_{4a+3}=6a+2+v_2(a!).
\]
Here $a\ge1$ in the first formula, $a\ge0$ in the second
(Theorem~\ref{thm:global-dyadic-degeneration};
Corollary~\ref{rad:cor:ell3-Rademacher-identity} for $\ell=3$).
For odd $\ell\ge5$ the explicit theta-block comparison
$\mathbf W_\ell^{\mathrm{dy}}$ in \eqref{eq:dyadic-comparison-form} of
weight $3/2$ and dual type has exact coefficientwise precision
\[
 v_2\!\left(2^{e_\ell}(q^{-\alpha_a}g_{\ell,a}^\Phi)_a
 -u_\ell\mathbf W_\ell^{\mathrm{dy}}\right)=
 \begin{cases}
 5+v_2(a),&\ell=4a+1,\\ 2,&\ell=4a+3,
 \end{cases}\qquad a\ge1,
\]
where $u_\ell=2^{e_\ell}g_{\ell,1}^1(0)$ is a $2$-adic unit
(Corollary~\ref{cor:dyadic-same-weight-congruence}).

If the lift may vary with its shadow fixed, the sharp clearing integer is
$D_{\min}=24/\gcd(24,\ell-1)$ (Theorem~\ref{thm:shadow-minimum}).
For $m\ge1$, Theorem~\ref{thm:optimal-modulus} shows that the congruence
$T_{\rm can}\mathcal G^+\equiv W_m\pmod m$ with integral
$W_m\in M_{3/2}^!(\sigma_\ell^\vee)$ is solvable exactly for
$m\mid T_{\rm can}/D_{\min}$; the corresponding optimal $2$-local
exponent is $e_\ell-v_2(D_{\min})$. With $B_\ell=\lfloor d/6\rfloor<k$,
$T_{\rm can}$ is already the least common denominator of
$g_{\ell,a}^1(n)$ for all $a$ and $0\le n\le B_\ell$
(Corollary~\ref{cor:canonical-finite-denominator}).
At $\ell=9$ the fixed same-weight theta block has exact precision $2^6$,
the Li--Schwagenscheidt construction gives congruence modulo $2^7$,
and the optimal varying comparator has precision $2^{13}$
(Remark~\ref{rem:dyadic-scope-priority} and Theorem~\ref{thm:optimal-modulus}).

Define the pole depth
$\beta(F)=\max(\{0\}\cup\{-\nu:\nu<0,\ [q^\nu]F^+\ne0\})$,
with vector coefficients. By \cite[Theorem~9.2 and Proposition~10.3]{DMZ},
the minimum complex
pole depth for the fixed shadow is $Z_\ell/(8\ell)$, where
$Z_\ell=\max\{g^2:g^2\mid\ell,\ \ell/g^2>1\}$.
At clearing integer $D_{\min}$ the residue equations admit integral
principal parts of minimum depth (Proposition~\ref{prop:depth-residue-conditions}).
Extension to lifts with all cleared coefficients integral is a separate
condition: the least additional clearing factor is the order of an
explicit class in a finite lattice quotient
(Theorem~\ref{thm:integral-depth-obstruction}). Exact Hermite normal form
calculations give simultaneous attainment at every odd $3\le\ell\le135$;
the general case remains open.

\subsection{Rademacher formulas}
\label{sec:intro-rademacher}
For moment recursions and asymptotics see
\cite[Section~4 and (5.1)]{AtkinGarvan}, \cite[Theorems~1.3--1.4]{Rausch}
and \cite[Theorem~1.1 and remark after Corollary~1.2]{BringmannMahlburgRhoades}.
Our polar sum $\mathbf G_\ell^{\mathrm P}$ has the canonical principal part
and shadow; its positive coefficients are given by increasing-modulus
Kloosterman--$I_{1/2}$ series (Theorem~\ref{rad:thm:spectral-realization}).
Define the normalized coefficients
$p_{\ell,b}(m)=\sqrt{\ell/2}[q^{m-\alpha_b}](G_{\ell,b}^{\mathrm P})^+/(2\pi i)$.
The cusp correction $\mathbf C_\ell=\mathbf G_\ell^{\mathrm A}-\mathbf G_\ell^{\mathrm P}$
is given by \eqref{eq:fully-calibrated-Rademacher}; it needs only
$p_{\ell,a}(m)$ with $\alpha_a<m\le B_\ell$ besides the principal part,
and vanishes for $2\le k\le6$. Each $\mu_{2j,k}(N)$ is a rational
affine-linear combination of $p_{\ell,a}(m)$, $0\le m\le\max\{N,B_\ell\}$
(Section~\ref{sec:moments}). No unknown positive-order moment value is
required, and we claim no improvement in computational complexity
over Rausch's recursions.

The Fourier transform is proved in Theorem~\ref{rad:prop:Whittaker-transform}
(cf.~\cite[Theorem~3.2]{JKK}). At the harmonic endpoint, the cutoff source
is orthogonal to cusp forms (Lemma~\ref{rad:lem:cutoff-source}).
By the opposite-sign cancellation in
\cite[Theorem~5.1]{AndersenAnderson}, the fixed-index tail is
$O(C^{-\varepsilon_\ell})$, $\varepsilon_\ell>0$
(Theorem~\ref{ps:thm:holomorphic-Bessel-series}); absolute convergence is not asserted.
For fixed $k$, the cusp correction can be computed with certified error
by orthogonal projection (Proposition~\ref{prop:cutoff-orthogonal-projection},
Theorem~\ref{thm:certified-fixed-parameter-calibration}), without an
effective constant in the Kloosterman-tail bound.
The coefficients $p_{\ell,a}(m)$ lie in the finite additive module
\eqref{eq:finite-coefficient-module}; algebraicity remains open in general.
For $2\le k\le6$ they are rational with bounded denominators.
At $k=2$ we relate Rademacher's partition formula \cite{Rademacher}
to the smallest-parts identity \cite{AndrewsSpt,AhlgrenAndersen}
and obtain marked Durfee symbol formulas (Section~\ref{sec:moments}).

We use the canonical lift and finite calibration from \cite{JinJoKRTI};
the arithmetic and Rademacher results proved here are not used there.

\section{Reconstruction formulas}
\label{sec:foundations}
\subsection{Conventions}
Write $e(x)=\exp(2\pi ix)$, $q^\alpha=e(\alpha\tau)$, $X=2\pi iz$,
$\zeta=e^X$, $\eta=q^{1/24}P$, $\Delta=\eta^{24}$,
$E_2=1-24\sum_{n\ge1}\sigma_1(n)q^n$, $\sigma_j(n)=\sum_{r\mid n}r^j$,
$E_4,E_6$ the normalized Eisenstein series, and $B_m(x)$ for the Bernoulli polynomials
$te^{xt}/(e^t-1)=\sum_m B_m(x)t^m/m!$.
By \cite[Proposition~3.1]{JinJo},
\begin{equation}
 R_k(\zeta;q)=P^{-1}\left[1+\sum_{r\ge1}(-1)^rq^{r(\ell r+1)/2}
 \left(\frac{1-\zeta}{1-\zeta q^r}+\frac{1-\zeta^{-1}}{1-\zeta^{-1}q^r}\right)\right].
 \label{eq:intro-modified-input}
\end{equation}
Since $R_k$ is symmetric and $PR_k(1;q)=1$, the odd moments vanish and
$\mu_{0,k}(N)=p(N)$, the partition number with $p(0)=1$.
Taylor identities are formal unless stated otherwise, and $q$-congruences are coefficientwise in $X$.

Use the standard lifts $\widetilde T=(T,1)$, $\widetilde S=(S,\sqrt\tau)$ in
$\Mp$ (principal square root for $\widetilde S$) and
$F|_{\kappa,\rho}\widetilde\gamma=
\varphi_\gamma^{-2\kappa}\rho(\widetilde\gamma)^{-1}F(\gamma\tau)$
for $\widetilde\gamma=(\gamma,\varphi_\gamma)$ with
$\varphi_\gamma^2=c_\gamma\tau+d_\gamma$.
The Petersson product $(F,G)_\kappa=\int_{\mathfrak F}
F^{\mathsf T}\overline G\,v^\kappa d\mu$ is linear in $F$;
$\mathfrak F$ is the standard fundamental domain and $d\mu=du\,dv/v^2$ (no volume factor).
The eta multiplier satisfies
$\eta(\gamma\tau)=\psi(\widetilde\gamma)\varphi_\gamma(\tau)\eta(\tau)$.
Put $D=(2\pi i)^{-1}\partial_\tau$, $\dd_\kappa=D-\kappa E_2/12$,
$\xi_\kappa F=2iv^\kappa\overline{\partial_{\bar\tau}F}$ and
$\Delta_\kappa=-v^2(\partial_u^2+\partial_v^2)+i\kappa v(\partial_u+i\partial_v)$.
In the $H_\kappa^+$ convention of \cite[Section~3]{BruinierFunke}, the shadow
lies in $S_{2-\kappa}(\rho^\vee)$; in the $\widetilde T$-eigenspace $e(\alpha)$,
\[
 F^+=\sum_{\substack{r\gg-\infty\\r\in\Z+\alpha}} c_F^+(r)q^r,\quad
 F^-=\sum_{\substack{r<0\\r\in\Z+\alpha}} c_F^-(r)\Gamma(1-\kappa,4\pi|r|v)q^r.
\]
Here $\Gamma(s,x)$ is the upper incomplete gamma function. Cuspidality
excludes the non-holomorphic zero mode; $F-\pp(F^+)$ decays exponentially,
where $\pp(F^+)$ is the sum of the nonpositive Fourier terms.

\subsection{Projected Weil type}
\label{sec:theta-representation}
For $M=2\ell$, use $\theta_{M,h}=\sum_{r\in2M\Z+h}q^{r^2/(4M)}$,
$\boldsymbol\theta_M=(\theta_{M,h})_{h\bmod2M}$, and the Weil type
$\rho_M$ with matrices \cite[Section~2.1, (2.3)]{LiSch}
\begin{align*}
 \rho_M(\widetilde T)&=\operatorname{diag}_{h\bmod2M}(e(h^2/(4M))),\\
 \rho_M(\widetilde S)_{r,h}&=e(-1/8-hr/(2M))/\sqrt{2M}.
\end{align*}
Use the real matrix $\Aproj_\ell$ with rows
\begin{equation}
 \mathbf a_j=\tfrac12(\mathbf e_{\ell+2j}^*+\mathbf e_{-(\ell+2j)}^*
 -\mathbf e_{\ell-2j}^*-\mathbf e_{-(\ell-2j)}^*),\quad 1\le j\le d,
 \label{eq:projection-row}
\end{equation}
in the ambient dual coordinate functionals modulo $4\ell$.
By \cite[Theorem~4.1]{JinJoKRTI},
\begin{align}
 \Aproj_\ell\Aproj_\ell^{\mathsf T}&=I_d,\label{ps:eq:A-orthonormal}\\
 \boldsymbol\Theta_\ell&=i\Aproj_\ell\boldsymbol\theta_M\in S_{1/2}(\sigma_\ell),
 \label{eq:projection-identity}\\
 \Aproj_\ell\rho_M(\widetilde\gamma)&=\sigma_\ell(\widetilde\gamma)\Aproj_\ell,
 \label{eq:intertwining}\\
 \sigma_\ell^\vee(\widetilde\gamma)&=\Aproj_\ell
 \overline{\rho_M(\widetilde\gamma)}\Aproj_\ell^{\mathsf T}.
 \label{ps:eq:dual-representation-compression}
\end{align}
The generators are $\sigma_\ell(\widetilde T)=\operatorname{diag}(e(\alpha_a))$,
$\sigma_\ell(\widetilde S)=e(-1/8)S_\ell$ with
$(S_\ell)_{jm}=2(-1)^{k+j+m}\sin(2\pi jm/\ell)/\sqrt\ell$.
The type is unitary of finite image, $S_\ell$ is real symmetric orthogonal,
and the frequencies of both types have gap
\begin{equation}
 \delta_\ell=\min_a\operatorname{dist}(\alpha_a,\Z)>0 .
 \label{eq:cusp-frequency-gap}
\end{equation}
Write $\mathbf e_a^\vee$ for the projected dual basis.

\subsection{The inverse theta frame}
\label{sec:theta-frame-inverse}
The higher Serre formula \cite[Theorem~1, (16)]{NSZ},
\begin{equation}
 \dd_\kappa^{[n]}G=\sum_{j=0}^n\binom nj(\kappa+j)_{n-j}(-E_2/12)^{n-j}D^jG
 \label{eq:higher-Serre-finite}
\end{equation}
($(a)_n$ the rising factorial, $(a)_0=1$) yields
\begin{equation}
 \sum_{n\ge0}\frac{\dd_{3/2}^{[n]}G}{n!(3/2)_n}Y^n
 =e^{-E_2Y/12}\sum_{n\ge0}\frac{D^nG}{n!(3/2)_n}Y^n .
 \label{eq:CK-generating-identity}
\end{equation}
The frame $\Wr_\ell$ has columns $\mathbf H_\ell^{\langle r\rangle}$
($0\le r<d$), where
$\mathbf H_\ell^{\langle0\rangle}=\mathbf H_\ell$,
$\mathbf H_\ell^{\langle r+1\rangle}=\dd_{1/2+2r}\mathbf H_\ell^{\langle r\rangle}$.
By the Wronskian formula \cite[(2.9)]{ZwegersPDE}
(see also \cite[Theorem~1.1]{MilasMortensonOno}) and
\cite[Proposition~2.4]{JinJoKRTI},
$\Wr_\ell=\sqrt{\ell/2}\operatorname{diag}(q^{\alpha_a})\Wr_\ell^{\rm nor}$
with $\Wr_\ell^{\rm nor}\in\operatorname{Mat}_d(\Q[[q]])$ and
$\det\Wr_\ell^{\rm nor}=\det\Wr_\ell^{\rm nor}(0)P^{d(2d-1)}$,
$\det\Wr_\ell^{\rm nor}(0)\ne0$.
The inverse from \cite[Theorem~5.1]{JinJoKRTI} is
\[
 \mathcal I_\ell:\bigoplus_{n=0}^{d-1}M_{2n+2}^!
 \longrightarrow M_{3/2}^!(\sigma_\ell^\vee).
\]
The same recursion applies to formal tuples: start from $\mathbf t=(t_n)_{n<d}$ by $P_{0,s}=t_s/c_s$, $P_{r,-1}=0$, and
\[
 P_{r+1,s}=\dd_{2+2r+2s}P_{r,s}-P_{r,s+1}
 -s(s+1/2)E_4P_{r,s-1}/144
\]
for $s\ge0$, $r+s+1<d$, and
$\mathcal I_\ell(\mathbf t)=\Wr_\ell^{-\mathsf T}(P_{r,0})_{r<d}$.
The normalized inverse
$\sqrt{\ell/2}\operatorname{diag}(q^{\alpha_a})\mathcal I_\ell$
preserves $q^m\Q[[q]]^d$ for integers $m\ge0$ and bounded denominators,
as proved there.
By \cite[Theorem~5.2 and \S4.3]{JinJoKRTI},
$(\mathbf G_\ell^{\mathrm A})^+=2\pi i\mathcal I_\ell((T_{\ell,n})_{n<d})$.
Its non-holomorphic part is the explicit Eichler integral
\cite[equation~(1.2)]{JinJoKRTI}.
Write $g_{\ell,a}(m)=[q^m]g_{\ell,a}(q)$, zero for $m<0$.
Use the odd theta function
$\thetaodd(z;\tau)=\sum_{m\in\Z}(-1)^m e((m+1/2)z)q^{(m+1/2)^2/2}
=\eta^3X+O(X^3)$.

\subsection{Principal part and finite calibration}
\label{sec:polar-shadow}
By \cite[Lemma~2.3 and Theorem~7.1]{JinJoKRTI}, $T_{\ell,n}\equiv V_{\ell,n}
\pmod{q^k}$ and the principal part is
$\Pcan_\ell=\sum_{(a,m)\in\mathcal S_\ell^{\rm pol}}c_{\ell,a}(m)
q^{m-\alpha_a}\mathbf e_a^\vee$, where
\begin{gather*}
 \mathcal S_\ell^{\rm pol}=\{(a,m):1\le a\le d,\ 0\le m<\alpha_a,\ m\in\Z\},\\
 c_{\ell,a}(m)=2\pi i\sqrt{2/\ell}g^1_{\ell,a}(m).
\end{gather*}
For $\ell=3$, $g^1_{3,1}(0)=-1/12$.
Write $c_{\mathbf G}^+(a,\nu)=[q^\nu]G_a^+$ and $b_n=\dim S_{2n+2}$;
$b_n\le B_\ell<k$ for $n<d$. Let $\Phi_{2n+2,r}$ be the integral
Miller basis with $[q^s]\Phi_{2n+2,r}=\delta_{sr}$ for $1\le r,s\le b_n$
\cite[Lemma~2.20]{SteinMiller}.

\begin{proposition}[Finite calibration {\cite[Theorem~7.2, Corollary~7.4 and Theorem~7.5]{JinJoKRTI}}]
\label{thm:finite-cusp-calibration}
A member $\widetilde{\mathbf G}$ of $H_{3/2}^+(\sigma_\ell^\vee)$ has principal
part $\Pcan_\ell$ exactly when it differs from $\mathbf G_\ell^{\mathrm A}$
by a cusp form; it then has shadow $-\boldsymbol\Theta_\ell$ and cannot be weakly holomorphic.
For such a lift set
\begin{equation}
 \epsilon_{n,r}(\widetilde{\mathbf G})=[q^r]\bigl(V_{\ell,n}
 -\Jet_{\ell,n}(\widetilde{\mathbf G}^+/(2\pi i))\bigr),
 \quad 0\le n<d,\quad 1\le r\le b_n.
 \label{eq:finite-calibration-data}
\end{equation}
With $F_n=\sum_{r=1}^{b_n}\epsilon_{n,r}\Phi_{2n+2,r}$ the correction is
$\mathbf G_\ell^{\mathrm A}-\widetilde{\mathbf G}=2\pi i\mathcal I_\ell((F_n)_{n<d})$.
Here $F_n=T_{\ell,n}-\Jet_{\ell,n}(\widetilde{\mathbf G}^+/(2\pi i))$;
only the principal part and coefficients with $\alpha_a<m\le B_\ell$
at $q^{m-\alpha_a}$ are required. The correction vanishes exactly
when all observations vanish.
\end{proposition}

\section{Exact dyadic denominators}
\label{sec:global-dyadic-reconstruction}

Congruences of shifted vectors are in
$\bigoplus_a q^{-\alpha_a}\Z_{(2)}[[q]]\mathbf e_a^\vee$.
Put
\begin{equation}
 \beta_{a,t}=\ell t^2/2+\omega_a t\quad(t\in\Z),\qquad
 \mathfrak p_j(T)=\frac1{(2j)!}\prod_{r=0}^{j-1}(T-(r+1/2)^2).
 \label{eq:dyadic-central-polynomial}
\end{equation}
Each $\beta_{a,t}$ is a nonnegative integer, zero only for $t=0$.
For $v\in\Z$,
\begin{equation}
 \mathfrak p_j((v+1/2)^2)=\binom{v+j}{2j},
 \label{eq:dyadic-binomial-evaluation}
\end{equation}
using the polynomial definition of the binomial coefficient also for
negative arguments.

\subsection{Central-factorial inversion}
For an admissible input \eqref{eq:dyadic-admissible-input}, define
\begin{align}
 \operatorname{Mom}_{j,\ell}^{\Phi}(n)&=(2j+1)![q^nX^{2j+1}]
 \left(\frac{e^{-\ell E_2X^2/24}}X-\frac{\Phi(e^X,q)}{2\sinh(X/2)}\right),
 \label{eq:dyadic-moments}\\
 \Lambda_n^\Phi(T^j)&=\operatorname{Mom}_{j,\ell}^\Phi(n),\quad
 \nu_{j,\ell}^\Phi(n)=\Lambda_n^\Phi(\mathfrak p_j(T+2\ell n)).
 \label{eq:dyadic-forcing}
\end{align}
The pole cancels since $\Phi(1,q)=1$. This defines $\Lambda_n^\Phi$
linearly on $\Q[T]$; write $\boldsymbol\nu_\ell^\Phi$ for the column
$(\sum_{n\ge0}\nu_{j,\ell}^\Phi(n)q^n)_{0\le j<d}$.
Set
\begin{equation}
 (\mathcal C_\ell(q))_{j,a}
 =\sum_{t\in\Z}(-1)^tq^{\beta_{a,t}}\mathfrak p_j((\omega_a+\ell t)^2).
 \label{eq:dyadic-reconstruction-matrix}
\end{equation}

\begin{proposition}[Central-factorial reconstruction]
\label{prop:dyadic-exact-interface}
For every admissible input,
\begin{equation}
 \mathcal C_\ell(q)\mathbf g_\ell^\Phi(q)=\boldsymbol\nu_\ell^\Phi(q).
 \label{eq:dyadic-exact-interface}
\end{equation}
\end{proposition}
\begin{proof}
Since $\Jet_{\ell,j}(F^\Phi)=t_j^\Phi$ for $j<d$, the difference
in \eqref{eq:dyadic-moments} equals
$-X\sum_{j<d}c_j\mathbf H_\ell^{\mathsf T}D^jF^\Phi X^{2j}$
modulo $X^{2d+1}$, by \eqref{eq:CK-generating-identity} at $Y=-\ell X^2/2$.
The Fourier expansions are
\begin{equation}
 H_{\ell,a}=-\sqrt{\ell/2}\sum_{t\in\Z}(-1)^t q^{\alpha_a+\beta_{a,t}},
 \quad F_a^\Phi=\sqrt{2/\ell}\,q^{-\alpha_a}g_{\ell,a}^\Phi .
 \label{eq:dyadic-HF-expansions}
\end{equation}
Since $c_j(2j+1)!=(-2\ell)^j$, we get
\begin{equation}
 \operatorname{Mom}_{j,\ell}^\Phi(n)=\sum_{a,t}(-1)^t
 g_{\ell,a}^\Phi(n-\beta_{a,t})
 (\omega_a^2-2\ell(n-\beta_{a,t}))^j,\quad j<d.
 \label{eq:dyadic-power-moment-interface}
\end{equation}
Apply $\Lambda_n^\Phi$ to $\mathfrak p_j(T+2\ell n)$, using
$\omega_a^2+2\ell\beta_{a,t}=(\omega_a+\ell t)^2$.
\end{proof}

\begin{lemma}[Integral inverse]
\label{lem:dyadic-integral-inverse}
$\mathcal C_\ell(q)\in\operatorname{GL}_d(\Z[[q]])$.
\end{lemma}
The entries are integral by \eqref{eq:dyadic-binomial-evaluation}, and
$(\mathcal C_\ell(0))_{j,a}=\binom{d-a+j}{2j}$.
In the reversed column order $r=d-a$, the entry is zero for $r<j$
and one for $r=j$. Thus the constant matrix is unitriangular and
\begin{equation}
 \mathbf g_\ell^\Phi=\mathcal C_\ell^{-1}\boldsymbol\nu_\ell^\Phi .
 \label{eq:dyadic-formal-reconstruction}
\end{equation}

\begin{lemma}[$2$-adic square classes]
\label{lem:dyadic-squareclass-stability}
For $s,n\in\Z$ and $j\ge0$, $\mathfrak p_j((s+1/2)^2+2\ell n)\in\Z_{(2)}$.
\end{lemma}
Four times the argument is $(2s+1)^2+8\ell n\in1+8\Z_2$, the square
of some $2v+1\in\Z_2^\times$. Equation~\eqref{eq:dyadic-binomial-evaluation}
extends by continuity to $v\in\Z_2$; the value is rational and $2$-integral.

\begin{theorem}[Independence of the dyadic fractional part]
\label{thm:dyadic-input-independence}
For admissible $\Phi,\Psi$, $\mathbf g_\ell^\Phi-\mathbf g_\ell^\Psi
\in\Z_{(2)}[[q]]^d$.
\end{theorem}
\begin{proof}
It suffices to compare with $1$. Symmetric integral Laurent polynomials
lie in $\Z[\zeta+\zeta^{-1}]$. Since $\Phi(1,q)=1$, each $q$-coefficient
of $\Phi-1$ is divisible by $\zeta+\zeta^{-1}-2$; hence
\begin{equation}
 \frac{\Phi(\zeta,q)-1}{\zeta^{1/2}-\zeta^{-1/2}}
 =\sum_{n,s\ge0}c_{n,s}q^n(\zeta^{s+1/2}-\zeta^{-s-1/2}),
 \quad c_{n,s}\in\Z,
 \label{eq:dyadic-input-decomposition}
\end{equation}
with finite $s$-support at each $n$. Hence
\begin{equation}
 \nu_{j,\ell}^\Phi(n)-\nu_{j,\ell}^1(n)
 =-\sum_{s\ge0}c_{n,s}(2s+1)\mathfrak p_j((s+1/2)^2+2\ell n).
 \label{eq:dyadic-forcing-change}
\end{equation}
By Lemma~\ref{lem:dyadic-squareclass-stability}, these entries are
$2$-integral. The conclusion follows from Lemma~\ref{lem:dyadic-integral-inverse}
and \eqref{eq:dyadic-formal-reconstruction}.
\end{proof}

\begin{corollary}[Integral difference for the rank input]
\label{cor:dyadic-integral-Appell-return}
$\mathbf g_\ell-\mathbf g_\ell^1\in\Z[[q]]^d$ for all odd $\ell\ge3$.
\end{corollary}
\begin{proof}
Put $N_{r,s}=(\ell r^2+r)/2+rs$ ($r\ge1$, $s\ge0$).
Expanding \eqref{eq:intro-modified-input} gives
\[
 (\Phi_\ell^{\mathrm{rk}}(e^X,q)-1)/(2\sinh(X/2))
 =-2\sum_{r\ge1,s\ge0}(-1)^rq^{N_{r,s}}\sinh((s+1/2)X).
\]
Since $(s+1/2)^2+2\ell N_{r,s}=(\ell r+s+1/2)^2$,
\eqref{eq:dyadic-forcing-change} becomes
\[
 \nu_{j,\ell}^{\Phi_\ell^{\mathrm{rk}}}(n)-\nu_{j,\ell}^{1}(n)
 =\sum_{N_{r,s}=n}(-1)^r(2s+1)\binom{\ell r+s+j}{2j}\in\Z .
\]
Use \eqref{eq:dyadic-formal-reconstruction}.
\end{proof}

\subsection{Valuations of the forcing terms}
For $\Phi=1$,
\begin{equation}
 \operatorname{Mom}_{j,\ell}^{1}(n)=
 \frac{(2j+1)!}{(j+1)!}(-\ell/24)^{j+1}[q^n]E_2^{j+1}
 -\mathbf1_{n=0}\frac{B_{2j+2}(1/2)}{2j+2}.
 \label{eq:dyadic-reference-moments}
\end{equation}
\begin{lemma}[Constant forcing]
\label{lem:dyadic-constant-valuations}
For indices in $0\le j<d$,
\begin{equation}
\begin{array}{c|cc}
 &\ell\equiv3\pmod4&\ell\equiv1\pmod4\\ \hline
 v_2(\nu^1_{2r,\ell}(0))&-6r-2-v_2(r!)&\ge-6r-1-v_2(r!)\\
 v_2(\nu^1_{2r+1,\ell}(0))&
 -6(r+1)-v_2((r+1)!)&-6(r+1)-v_2((r+1)!)
\end{array}
\label{eq:dyadic-constant-valuations}
\end{equation}
If $\ell=4a+1$ ($a\ge1$), equality in the bound holds at $r=a-1$.
\end{lemma}
\begin{proof}
Let $Y(y)=2\operatorname{arsinh}(y/2)$ and
$H(y)=ye^{-\ell Y(y)^2/24}/Y(y)$.
The function $F=\sinh(\omega Y(y))$ satisfies
$(4+y^2)F''+yF'-4\omega^2F=0$. Its coefficients are
$[y^{2j+1}]F=\omega\mathfrak p_j(\omega^2)/(2j+1)$,
with successive ratio
$(\omega^2-(j+1/2)^2)/((2j+2)(2j+3))$.
By \eqref{eq:dyadic-moments}, the image of $F/\omega$ under $\Lambda_0^1$
(with $T=\omega^2$) is $(H(y)-1)/y$. Hence
\begin{equation}
 \nu_{j,\ell}^1(0)=(2j+1)[s^{j+1}]H(\sqrt s).
 \label{eq:dyadic-H-coefficients}
\end{equation}
Put $f(t)=\operatorname{arsinh}(\sqrt t)/\sqrt t$ and
$h(t)=\sqrt{1+t}f(t)=\sum_{m\ge0}h_m t^m$.
Then $2t(1+t)h'+h=1+t$ and $2t(\log f)'=1/h-1$.
Thus $h_0=1$, $h_1=1/3$ and $(2m+1)h_m=-2(m-1)h_{m-1}$ for $m\ge2$,
so $1/h\equiv(1+t)^{-1}\pmod2$ and
$v_2([t^m]\log f)=-1-v_2(m)$ for $m\ge1$.
The function $b(t)=(\operatorname{arsinh}\sqrt t)^2$ satisfies
$2t(1+t)b''+(1+2t)b'=1$, $b(0)=0$. Hence
$[t^m]b=(-1)^{m-1}4^m/(2m^2\binom{2m}m)$.
Its valuation $2m-1-2v_2(m)-s_2(m)$ (where $s_2$ is the binary digit sum)
is greater than $-v_2(m)$ for $m\ge2$: for $m=2^au$ with $u$ odd,
$s_2(m)+a\le u+a\le m<2m-1$.
Hence the coefficients of degree $m\ge2$ of
$\log H(\sqrt{4t})=-\log f(t)-\ell b(t)/6$ have the valuations of
$-\log f$. Rescaling gives
\begin{gather*}
 \log H(\sqrt{8z})=Az+Bz^2+R(z),\\
 A=(1-\ell)/3,\quad v_2(B)=0,\quad v_2([z^m]R)=m-1-v_2(m)\ (m\ge3).
\end{gather*}
Put $L=Az+R\in2z\Z_{(2)}[[z]]$, $E=e^L\equiv1\pmod2$ by Legendre.
Write $L=L_{\rm even}+L_{\rm odd}$. The odd part of $L$ is $Az\bmod4$;
$j-v_2(j!)\ge2$ for odd $j\ge3$, and $e^{L_{\rm even}}\equiv1\pmod2$.
Thus $\Odd_z E=e^{L_{\rm even}}\sinh(L_{\rm odd})\equiv Az\pmod4$,
and $[z]E=A$.

Since $v_2((r-i)!)\le v_2(r!)$ for $0\le i\le r$,
in $Ee^{Bz^2}$ at degree $2r$, $B^r/r!$ has valuation $-v_2(r!)$
and every other term has greater valuation. At degree $2r+1$,
if $v_2(A)=1$, $AB^r/r!$ has valuation $1-v_2(r!)$ while other terms
have valuation at least $2-v_2(r!)$; if $4\mid A$ this latter bound
holds for all terms. Subtract $3(j+1)$ from the valuation of
$[z^{j+1}]H(\sqrt{8z})$ by \eqref{eq:dyadic-H-coefficients}.

For $\ell=4a+1$ and $m=a-1$, we have
$v_2([z^3]E)=v_2([z^3]R+A^3/6)=2$. In
\[
 m![z^{2m+1}]H(\sqrt{8z})=
 \sum_{i=0}^m\frac{m!}{(m-i)!}B^{m-i}[z^{2i+1}]E
\]
all odd coefficients of $E$ are divisible by $4$.
If $m$ is even, $v_2(A)=2$ and every $i>0$ term contains $m$.
If $m$ is odd, $v_2(A)\ge3$, the $i=1$ term has valuation $2$ and
each $i\ge2$ term contains $m-1$. Thus the sum has valuation $2$,
giving equality at $j=d-2$.
\end{proof}

\begin{lemma}[Positive-order forcing]
\label{lem:dyadic-positive-order-bound}
For odd $\ell$, $n>0$ and $j\ge0$,
\begin{equation}
 v_2(\nu^1_{j,\ell}(n))\ge L_j:=\lceil j/2\rceil-2j-v_2((2j)!).
 \label{eq:dyadic-positive-order-bound}
\end{equation}
If $\ell\equiv1\pmod4$, then $2^{-L_j}\nu^1_{j,\ell}(n)\equiv
\sigma_1(n)\pmod{2\Z_{(2)}}$.
\end{lemma}
\begin{proof}
Write $S=\sum_{n\ge1}\sigma_1(n)q^n$, $c=-\ell/3$. Define the
$\Q$-linear maps $\mathbb E_v:\Q[T]\to\Q[v]$ and
$\mathcal M_n:\Q[T]\to\Q$ by
$\mathbb E_v(T^r)=v^r(2r+1)!!$ and
$\mathcal M_n(T^r)=4^r\operatorname{Mom}_{r,\ell}^1(n)$, $r\ge0$.
By \eqref{eq:dyadic-reference-moments} and
$E_2^{r+1}-1=-24(r+1)S\int_0^1(1-24St)^r dt$,
for every polynomial $P$,
\begin{equation}
 \mathcal M_n[P]=\ell[q^n]S\int_0^1\mathbb E_{c(1-24St)}[P]\,dt
 \quad(n>0).
 \label{eq:dyadic-formal-Gaussian}
\end{equation}
These are polynomial integrals. Put $Z=St$, $v=c(1-24Z)$,
$b=8\ell n-1$, $U=T+b$, and $M_j=\mathbb E_v(U^j)$.
By the definition of $\mathbb E_v$,
\[
 \sum_{j\ge0}M_j\frac{x^j}{j!}=e^{bx}(1-2vx)^{-3/2}.
\]
Hence
\begin{equation}
 M_{j+1}=(b+(2j+3)v)M_j-2vbjM_{j-1}\quad(j\ge1),
 \quad M_0=1,\ M_1=b+3v .
 \label{eq:dyadic-moment-recurrence}
\end{equation}
Both multipliers have even constants and $Z$-coefficients divisible
by $8$ and $16$, respectively; $M_1$ has even constant and
$Z$-coefficient divisible by $8$. Induction yields
$v_2([Z^h]M_j)\ge\lceil j/2\rceil+2h$ since
$\lceil(j+1)/2\rceil=\lceil(j-1)/2\rceil+1$.
For $\ell\equiv1\pmod4$, at $Z=0$ the first multiplier has valuation
$1$ for even $j$ and at least $2$ for odd $j$; the second has valuation
$1+v_2(j)$. Starting with $M_1(0)\equiv2\pmod4$, the first term for even
$j$ and the second for odd $j$ uniquely attain the bound. Thus
$v_2(M_j(0))=\lceil j/2\rceil$.

Set $\mathcal Q_j(T)=\prod_{a<j}(T-(2a+1)^2)$.
By \eqref{eq:dyadic-central-polynomial} and \eqref{eq:dyadic-forcing},
\[
 \mathcal M_n[\mathcal Q_j(T+8\ell n)]=4^j(2j)!\nu^1_{j,\ell}(n),
 \quad \mathcal Q_j(T+8\ell n)=\prod_{a<j}(U-4a(a+1)).
\]
The coefficient of $U^i$ for $i<j$ is divisible by $8^{j-i}$.
Since $3(j-i)+\lceil i/2\rceil\ge\lceil j/2\rceil+2$,
the same valuation bound and leading parity hold for this polynomial.
As $\int_0^1 Z^h\,dt=S^h/(h+1)$, the excess valuation for $h\ge1$
is at least $2h-v_2(h+1)\ge1$. For $\ell\equiv1\pmod4$ the normalized
residue of the $h=0$ term of \eqref{eq:dyadic-formal-Gaussian} is
$\sigma_1(n)$. The claims follow from the factor $4^j(2j)!$ above.
\end{proof}

\subsection{The theta-block comparison}
For $\ell\ge5$ define $e_\ell$ and $r_\ell$ by
\begin{equation}
 \begin{array}{c|cc}
 & e_\ell&r_\ell\\\hline
 \ell=4a+1 &6a+v_2(a!)&4+v_2(a)\\
 \ell=4a+3 &6a+2+v_2(a!)&2
 \end{array}\quad(a\ge1),
 \label{eq:dyadic-e-r}
\end{equation}
and $u_\ell=2^{e_\ell}\nu^1_{d-1,\ell}(0)\in\Z_{(2)}^\times$.
The last row of $\mathcal C_\ell(0)$ is $(1,0,\ldots,0)$, giving
$\nu^1_{d-1,\ell}(0)=g^1_{\ell,1}(0)$.
Since $L_j-L_{j+1}=2+v_2(2j+2)-(\lceil(j+1)/2\rceil-\lceil j/2\rceil)\ge2$
and $L_{d-1}=r_\ell-e_\ell$ (use $v_2((2r)!)=r+v_2(r!)$),
the preceding lemmas give the bounds on $v_2(2^{e_\ell}\nu^1_{j,\ell}(n))$:
\[
 \begin{array}{c|cc}
 (j,n)&\ell\equiv1\pmod4&\ell\equiv3\pmod4\\\hline
 (d-1,0)&0&0\\
 (d-2,0)&r_\ell+1&r_\ell\\
 j<d-2,\ n=0&\ge r_\ell+1&\ge r_\ell\\
 j=d-1,\ n>0&\ge r_\ell&\ge r_\ell\\
 j<d-1,\ n>0&\ge r_\ell+2&\ge r_\ell+2
 \end{array}
\]
For $\ell\equiv1\pmod4$ we also have
$2^{e_\ell-r_\ell}\nu^1_{d-1,\ell}(n)\equiv\sigma_1(n)\pmod2$ for $n>0$,
with equality of the bound at $n=1$. In particular
\begin{equation}
 2^{e_\ell}\boldsymbol\nu^1_\ell\equiv u_\ell\mathbf e_d
 \pmod{2^{r_\ell}\Z_{(2)}[[q]]^d},
 \label{eq:dyadic-forcing-degeneration}
\end{equation}
where $\mathbf e_d$ is the last forcing coordinate.

Define
\begin{align}
 \mathcal A(z;\tau)&=\thetaodd(z;\tau)/\eta^3
 =(\zeta^{1/2}-\zeta^{-1/2})
 \prod_{n\ge1}\frac{(1-\zeta q^n)(1-\zeta^{-1}q^n)}{(1-q^n)^2},
 \label{eq:dyadic-A}\\
 \mathcal P_\ell&=\mathcal A(2z;\tau)\mathcal A(z;\tau)^{\ell-4}.
 \label{eq:dyadic-Psi}
\end{align}
The theta-block \cite{GSZThetaBlocks} uses the laws \cite{EichlerZagier}
\begin{align}
 \mathcal A(z/(c\tau+d);\gamma\tau)&=(c\tau+d)^{-1}
 e^{\pi i c z^2/(c\tau+d)}\mathcal A(z;\tau),\label{eq:dyadic-A-modular}\\
 \mathcal A(z+\lambda\tau+\mu;\tau)&=(-1)^{\lambda+\mu}
 q^{-\lambda^2/2}\zeta^{-\lambda}\mathcal A(z;\tau).\label{eq:dyadic-A-elliptic}
\end{align}
The theta and eta multipliers cancel. Put
\begin{equation}
 K_{\ell,a}(q)=[\zeta^{\omega_a}]\mathcal P_\ell(z;\tau)
 =\sum_{n\ge0}K_{\ell,a}(n)q^n .
 \label{eq:dyadic-profile}
\end{equation}
The block is even; if $c_r=[\zeta^r]\mathcal P_\ell$, $r\in\Z+1/2$,
then $c_{r+\ell}=-q^{r+\ell/2}c_r$ by the elliptic law. At $r=-\ell/2$,
$c_{\ell/2}=-c_{-\ell/2}=-c_{\ell/2}$, so this residue class vanishes.
The remaining classes have representatives $\pm\omega_a$; hence
\begin{equation}
 \mathcal P_\ell(z;\tau)=\sum_aK_{\ell,a}
 \sum_{t\in\Z}(-1)^tq^{\beta_{a,t}}
 (\zeta^{\omega_a+\ell t}+\zeta^{-\omega_a-\ell t}).
 \label{eq:dyadic-full-theta-expansion}
\end{equation}
Since $\mathcal A(X/(2\pi i);\tau)=X+O(X^3)$, the block starts with
$2X^{\ell-3}$, where $\ell-3=2(d-1)$. Apply
$\mathfrak p_j(\partial_X^2)/2$ at zero: the result is zero for $j<d-1$;
for $j=d-1$ the leading term $\partial_X^{2j}/(2(2j)!)$ gives one.
Hence
\begin{equation}
 \mathcal C_\ell\mathbf K_\ell=\mathbf e_d,\qquad
 \mathbf K_\ell=(K_{\ell,a})_{a=1}^d .
 \label{eq:dyadic-profile-response}
\end{equation}

\begin{theorem}[Exact $2$-primary denominator]
\label{thm:global-dyadic-degeneration}
For every admissible $\Phi$ and odd $\ell\ge5$,
\begin{equation}
 2^{e_\ell}\mathbf g_\ell^\Phi\in\Z_{(2)}[[q]]^d,\qquad
 2^{e_\ell}\mathbf g_\ell^\Phi\equiv u_\ell\mathbf K_\ell
 \pmod{2^{r_\ell}\Z_{(2)}[[q]]^d}.
 \label{eq:global-dyadic-congruence}
\end{equation}
Moreover the minimum coefficient valuation is $-e_\ell$, attained
at $(a,n)=(1,0)$.
\end{theorem}
Indeed Theorem~\ref{thm:dyadic-input-independence} gives
$v_2(2^{e_\ell}(\mathbf g_\ell^\Phi-\mathbf g_\ell^1))
\ge e_\ell\ge r_\ell+2$, so it suffices to take $\Phi=1$.
Apply $\mathcal C_\ell^{-1}$ to \eqref{eq:dyadic-forcing-degeneration}
and use \eqref{eq:dyadic-profile-response}.
The largest exponent of $(\zeta-\zeta^{-1})
(\zeta^{1/2}-\zeta^{-1/2})^{\ell-4}$ is $\omega_1$ with coefficient one.
Thus $K_{\ell,1}(0)=1$ gives exactness.

\begin{proposition}[The Jacobi block and its Weil type]
\label{prop:dyadic-Jacobi-Weil-type}
The block $\mathcal P_\ell$ is a weakly holomorphic Jacobi form of
weight $3-\ell$, index $\ell/2$, elliptic character $(-1)^{\lambda+\mu}$
and trivial modular character. Its vector
\begin{equation}
 \mathbf V_\ell=(q^{-\alpha_a}K_{\ell,a})_a
 \in M_{5/2-\ell}^{!}(\sigma_\ell^\vee).
 \label{eq:dyadic-V-vector}
\end{equation}
\end{proposition}
\begin{proof}
The laws \eqref{eq:dyadic-A-modular}--\eqref{eq:dyadic-A-elliptic}
give weight $-1$ and index $1/2$ for $\mathcal A$, hence the first claim.
Extend the theta vector to $\boldsymbol\theta_M(\tau,w)$ with component
$\sum_{r\in2M\Z+h}q^{r^2/(4M)}e(rw)$. Separating even and odd $t$ gives
\begin{equation}
 q^{\alpha_a}\sum_t(-1)^tq^{\beta_{a,t}}
 (\zeta^{\omega_a+\ell t}+\zeta^{-\omega_a-\ell t})
 =-2(\Aproj_\ell\boldsymbol\theta_M(\tau,z/2))_a .
 \label{eq:dyadic-projector-identity}
\end{equation}
By \eqref{eq:dyadic-full-theta-expansion},
$\mathcal P_\ell=-2\mathbf V_\ell^{\mathsf T}\Aproj_\ell
\boldsymbol\theta_M(\tau,z/2)$. Uniqueness of theta decomposition and
\eqref{eq:intertwining} give the weight and dual type.
The components have no exponents below $-\alpha_a$.
\end{proof}

\begin{lemma}[Eisenstein congruences]
\label{lem:dyadic-Eisenstein-congruences}
For $a\ge1$,
\begin{equation}
 \begin{aligned}(E_4^a-1)/2^{4+v_2(a)}&\equiv \sum_{n\ge1}\sigma_1(n)q^n\pmod{2\Z_{(2)}[[q]]},\\
 E_6E_4^{a-1}&\equiv1\pmod8 .\end{aligned}
 \label{eq:dyadic-Eisenstein-congruences}
\end{equation}
\end{lemma}
Expand $E_4^a=(1+240\sum_{n\ge1}\sigma_3(n)q^n)^a$. The linear term gives the first residue
since $\sigma_3(n)\equiv\sigma_1(n)\pmod2$ and $15a/2^{v_2(a)}$ is odd.
For $2\le m\le a$ the higher terms have valuation at least $4m+v_2(a)-v_2(m)\ge7+v_2(a)$, since $v_2(16^m\binom am)\ge4m+v_2(a)-v_2(m)$.
The second congruence uses $E_4\equiv1\pmod{16}$ and $E_6\equiv1\pmod8$.

For $\ell\ge5$ put
\begin{equation}
 \mathcal E_\ell=\begin{cases}E_4^a,&\ell=4a+1,\\
 E_6E_4^{a-1},&\ell=4a+3,\end{cases}\quad
 \mathbf W_\ell^{\mathrm{dy}}=\mathcal E_\ell\mathbf V_\ell
 \in M_{3/2}^{!}(\sigma_\ell^\vee).
 \label{eq:dyadic-comparison-form}
\end{equation}
\begin{corollary}[Exact congruence precision]
\label{cor:dyadic-same-weight-congruence}
For every such $\ell$ and admissible $\Phi$,
\begin{align}
 v_2(2^{e_\ell}\mathbf g_\ell^\Phi-u_\ell\mathbf K_\ell)&=r_\ell,\\
 v_2(2^{e_\ell}(q^{-\alpha_a}g_{\ell,a}^\Phi)_a-u_\ell\mathbf W_\ell^{\mathrm{dy}})
 &=\begin{cases}r_\ell+1,&\ell\equiv1\pmod4,\\r_\ell,&\ell\equiv3\pmod4.\end{cases}
 \label{eq:dyadic-same-weight-congruence}
\end{align}
These are coefficient precisions, not equalities of harmonic forms or
shadows.
\end{corollary}
\begin{proof}
It suffices to take $\Phi=1$. Multiplication by $\mathcal C_\ell$ preserves
valuation, since both it and its inverse preserve
$2^s\Z_{(2)}[[q]]^d$ for $s\in\Z$. After removal of the shifts and
multiplication by $\mathcal C_\ell$, the two differences are
$2^{e_\ell}\boldsymbol\nu^1_\ell-u_\ell\mathbf e_d$ and
$2^{e_\ell}\boldsymbol\nu^1_\ell-u_\ell\mathcal E_\ell\mathbf e_d$.
The constant term of the last row cancels in both.
By the forcing table the first vector has valuation $r_\ell$, attained
at $(j,n)=(d-1,1)$ for $\ell\equiv1\pmod4$ and $(d-2,0)$ otherwise.
If $\ell=4a+1$, Lemma~\ref{lem:dyadic-Eisenstein-congruences} cancels
the positive-order residues of the last row since $u_\ell$ is odd.
The second valuation is $r_\ell+1$, attained at $(d-2,0)$.
If $\ell=4a+3$, $\mathcal E_\ell\equiv1\pmod8$, so the second valuation
remains $r_\ell=2$, attained at $(d-2,0)$.
\end{proof}

\begin{remark}[Other lifts]
\label{rem:dyadic-scope-priority}
Mock-to-weakly-holomorphic congruences are known, e.g.\
\cite[Corollary~1.4]{Olivetto}. We compute the precision of the specified
theta-block comparator after fixing the Appell normalization
(cf.~\cite[Section~4]{GSZThetaBlocks}).
For $M=2\ell$ let $F^\star$ be the lift of
\cite[Theorem~1.1(2)]{LiSch} with shadow $\sqrt M\,\boldsymbol\theta_M/(2\pi)$
and $288(F^\star)^+$ integral ($\gcd(M,4)=2$).
The central relation gives $F^\star_h=F^\star_{-h}$, so the projection
introduces no extra denominator. By \eqref{eq:projection-identity},
$\xi_{3/2}\mathcal G=\sqrt{2\ell}\Aproj_\ell\boldsymbol\theta_M/(4\pi)
=\xi_{3/2}(\Aproj_\ell F^\star/2)$.
For $\ell\ge5$, $2^{e_\ell}(\mathcal G-\Aproj_\ell F^\star/2)$ is a
$2$-integral weakly holomorphic form congruent to $2^{e_\ell}\mathcal G^+$
modulo $2^{e_\ell-6}$ since $576=2^6\cdot9$ and $e_\ell\ge6$.
The pole bound of \cite[Remark~1.2]{LiSch} gives shifted indices $n\ge0$.
At $\ell=9$ this precision is $2^7$ instead of $2^6$ for the fixed
theta block; Section~\ref{app:shadow-minimum} treats the varying comparator.
\end{remark}

\section{Minimum denominator and optimal congruences}
\label{app:shadow-minimum}
\subsection{Lifts of fixed shadow}
Recall $D_{\min}=12/\gcd(12,d)$ and $T_{\rm can}$ from the introduction.
We allow arbitrary finite principal parts in the first two theorems.

\begin{theorem}[Minimum clearing integer]
\label{thm:shadow-minimum}
For $F\in H_{3/2}^+(\sigma_\ell^\vee)$ with
$\xi_{3/2}F=\xi_{3/2}\mathcal G$, every positive integer clearing $F^+$
is a multiple of $D_{\min}$, and this bound is attained.
\end{theorem}
\begin{proof}
Put $\mathbf h=-\sqrt{2/\ell}\mathbf H_\ell$, integral by
\eqref{eq:dyadic-HF-expansions}. By \eqref{eq:dyadic-power-moment-interface}
at $j=0$ and the initial gap,
\begin{equation}
 \mathbf h^{\mathsf T}\mathcal G^+
 =(1-\ell E_2)/24+O(q^k)=(1-\ell)/24+\ell q+O(q^2).
 \label{eq:shadow-ct}
\end{equation}
The contraction of the weakly holomorphic difference $\mathcal G-F$ with $\mathbf h$ is weakly
holomorphic of weight two; its constant term vanishes by the residue
theorem on the modular curve. If the positive integer $c$ clears $F^+$,
\[
 [q^0](\mathbf h^{\mathsf T}cF^+)=c(1-\ell)/24\in\Z,
\]
so $D_{\min}\mid c$.

For attainment, let $y=2\sinh(X/2)$, $x=2\cosh(X/2)$,
$Y=y^2=\zeta+\zeta^{-1}-2$, $b=\ell E_2/24$.
By \cite[Theorem~3.1(a)]{GritsenkoWang} there is an integral weak Jacobi
form $\psi_d$ of weight zero and index $d$ with
$[q^0]\psi_d=(12+dY)/\gcd(12,d)$. Its value at $z=0$ is a
holomorphic modular form of weight zero, hence the constant $D_{\min}$. Define the meromorphic weight-two, index-$\ell/2$ form
\[
 J=\frac{\mathcal A(2z)}{\mathcal A(z)^3}\frac{\psi_d(\tau,z)}{D_{\min}}
 = 2/X^2+O(1).
\]
By \eqref{eq:dyadic-A}, $\mathcal A(z)/y$ and $\mathcal A(2z)/(xy)$
are integral units in $\Z[Y][[q]]$ equal to one at $Y=0$.
Evenness makes $\psi_d$ polynomial in $Y$ coefficientwise. Thus
\begin{equation}
 D_{\min}(1/Y-J/x)=
 \frac{D_{\min}-\frac{\mathcal A(2z)}{xy}
 (\frac{\mathcal A(z)}{y})^{-3}\psi_d}{Y}
 \in\Z[Y][[q]],
 \label{eq:shadow-jacobi}
\end{equation}
since the numerator is integral and vanishes at $Y=0$.

Set $M_i=(2i+1)!(-b)^{i+1}/(i+1)!$,
$L_j=\sum_{i=0}^j\binom ji(2\ell D)^{j-i}M_i$, and
$U=-2/X^2+2\sum_{j\ge0}L_jX^{2j}/(2j)!$.
Then $[X^{2j}]e^{-bX^2}(U+J)\in M_{2j+2}$ for $j\ge0$:
by the Jacobi law, $[X^{2j}]e^{-bX^2}J$ transforms with weight $2j+2$.
For $U$, let $\delta=12\partial_{E_2}$ on $\Q[E_2,E_4,E_6]$.
Ramanujan's relations give $[\delta,D]f=wf$ and
$[\delta,D^s]f=s(w+s-1)D^{s-1}f$ for homogeneous $f$ of weight $w$.
Now $\delta M_0=-\ell/2$ and $\delta M_i=-\ell i(2i+1)M_{i-1}$
for $i\ge1$. For $j\ge1$ the coefficient of
$\binom{j-1}i(2\ell D)^{j-1-i}M_i$ in $\delta L_j$ is
$2\ell j(i+j+1)-\ell j(2i+3)=\ell j(2j-1)$.
Hence $\delta L_0=-\ell/2$ and
$\delta L_j=\ell j(2j-1)L_{j-1}$ for $j\ge1$.
Since $\delta b=\ell/2$ and $\delta U=(\ell/2)X^2U$,
$\delta(e^{-bX^2}U)=0$. Its homogeneous coefficients lie in
$\ker\delta=\Q[E_4,E_6]$.
The $X$-poles cancel and there are no negative $q$-powers.

Use $\boldsymbol\vartheta=-2\Aproj_\ell\boldsymbol\theta_M(\tau,z/2)$
of weight $1/2$, type $\sigma_\ell$ and index $\ell/2$.
By \eqref{eq:dyadic-projector-identity},
$[X^{2j}]\boldsymbol\vartheta=2(2\ell)^jD^j\mathbf h/(2j)!$.
Solve
\begin{equation}
 \boldsymbol\vartheta^{\mathsf T} W=U+J+O(X^{2d}).
 \label{eq:shadow-interpolate}
\end{equation}
The first $d$ coefficient vectors of $e^{-bX^2}\boldsymbol\vartheta$ have
weights $1/2+2j$ and type $\sigma_\ell$. Their matrix is a triangular
column change of $(D^j\mathbf h)_{j<d}$ with diagonal factors
$2(2\ell)^j/(2j)!$. The ordinary Serre derivative columns are a
unitriangular change of the ordinary derivative columns.
Hence both the matrix on $\Hh$ and its normalized constant matrix
are invertible by Section~\ref{sec:theta-frame-inverse}.
By the transformation laws and uniqueness, $W\in M_{3/2}^!(\sigma_\ell^\vee)$.
The normalized matrix and right-hand side have rational coefficients,
so $q^{\alpha_a}W_a\in\Q[[q]]$.

For $\mathcal G^1=(q^{-\alpha_a}g_{\ell,a}^1)_a$,
$\boldsymbol\vartheta^{\mathsf T}\mathcal G^1=U+x/Y+O(X^{2d})$.
Indeed by \eqref{eq:dyadic-power-moment-interface} its $q^nX^{2j}$
coefficient times $(2j)!/2$ equals $\Lambda_n^1((T+2\ell n)^j)$ for $j<d$.
The exponential term of \eqref{eq:dyadic-moments} gives $M_i$ and
after translation $L_j$. The remaining term contributes only at $n=0$,
via $2\partial_X(-1/y)=x/Y$, whose pole cancels $-2/X^2$.

By \eqref{eq:shadow-interpolate} and the preceding identity,
$\boldsymbol\vartheta^{\mathsf T}(\mathcal G^1-W)/x
=1/Y-J/x+O(Y^d)$, since $Y=X^2+O(X^4)$.
The matrix on the shifted coefficients of $\mathcal G^1-W$ is
$\mathcal C_\ell$: for $s=|\omega_a+\ell t|-1/2$,
\[
 (\zeta^{s+1/2}+\zeta^{-s-1/2})/x=\sum_{j=0}^s\binom{s+j}{2j}Y^j
\]
since both sides start with $1,1+Y$ and satisfy
$P_{s+1}=(Y+2)P_s-P_{s-1}$. Thus \eqref{eq:shadow-jacobi} and the
integral inverse give $D_{\min}(\mathcal G^1-W)$ integral.
Corollary~\ref{cor:dyadic-integral-Appell-return} gives the same with
$\mathcal G^+$; the lift $F_0=\mathcal G-W$ attains the minimum.
\end{proof}

\begin{theorem}[Optimal modulus]
\label{thm:optimal-modulus}
For $m\in\Z_{>0}$, the congruence
$T_{\rm can}\mathcal G^+\equiv W_m\pmod m$ with integral
$W_m\in M_{3/2}^!(\sigma_\ell^\vee)$ is solvable exactly when
$m\mid T_{\rm can}/D_{\min}$.
Over $\Z_{(2)}$ the largest exponent $s$ for congruence of
$2^{e_\ell}\mathcal G^+$ modulo $2^s$ to a $2$-integral form of
this space is $e_\ell-v_2(D_{\min})$.
\end{theorem}
\begin{proof}
By Theorem~\ref{thm:shadow-minimum}, $D_{\min}\mid T_{\rm can}$;
the construction there gives $T_{\rm can}W$ integral and
$T_{\rm can}W\equiv T_{\rm can}\mathcal G^+\pmod{T_{\rm can}/D_{\min}}$.
Conversely the polar coefficients of $\mathbf h^{\mathsf T}W_m$
are divisible by $m$ by \eqref{eq:shadow-ct}.
For $h\ge1$ the integral weight-two form
$(E_4^2E_6/\Delta)(E_4^3/\Delta)^{h-1}$ has leading term $q^{-h}$.
Successive subtraction of its integer multiples divisible by $m$
removes all polar terms. The remainder lies in $M_2=0$.
Thus the entire contraction is zero modulo $m$; its constant and
linear coefficients, by \eqref{eq:shadow-ct}, imply
\[
 m\mid\gcd(T_{\rm can}(\ell-1)/24,T_{\rm can}\ell)=T_{\rm can}/D_{\min}
\]
since $(\ell-1)/\gcd(24,\ell-1)$ is coprime to
$D_{\min}$ and $\ell$. Over $\Z_{(2)}$ remove the odd part of
$T_{\rm can}$, using $v_2(T_{\rm can})=e_\ell$ by
Theorem~\ref{thm:global-dyadic-degeneration} and the $\ell=3$ case of
Corollary~\ref{rad:cor:ell3-Rademacher-identity}.
\end{proof}

\begin{corollary}[Finite determination of $T_{\rm can}$]
\label{cor:canonical-finite-denominator}
$T_{\rm can}$ is the least common denominator of $g_{\ell,a}(n)$
for all $a$ and $0\le n\le B_\ell$.
\end{corollary}
\begin{proof}
Let $T_0$ be this finite denominator. By \eqref{eq:shadow-ct},
$D_{\min}\mid T_0$, so $T_0(\mathcal G^+-W)$ is integral.
Hence $T_0W$ is integral through shifted order $B_\ell$. The even weak
Jacobi form $H=T_0\boldsymbol\vartheta^{\mathsf T}W$ of weight two
and index $\ell/2$ has that integrality and sign
$(-1)^{\lambda+\mu}$, by \eqref{eq:dyadic-projector-identity}.
At $z=(\lambda\tau+\mu)/2$ its multiplier from $-z$ to $z$ is
$(-1)^{\lambda+\mu+\ell\lambda\mu}$, so it vanishes at the three
nonzero half-periods. These are precisely the simple zeros of
$V=\mathcal A(2z)/\mathcal A(z)$ modulo the lattice.
The $q$-shifts in $H$ cancel to nonnegative integers since
$\beta_{a,t}\ge0$. Thus $H/V$ is weak Jacobi of weight two and index $d-1$ with trivial
character. With $x,Y$ as in the attainment proof, it is integral through $q^{B_\ell}$ because $V/x$ is an
integral unit in $\Z[Y][[q]]$, and division of each symmetric pair of
half-integral powers by $x$ gives an integral polynomial in $Y$.
For $d>1$, \cite[Theorem~3.2]{GritsenkoWang} gives integrality at all
orders since $\lfloor((d-1)+1)/6\rfloor=B_\ell$; for $d=1$, $H/V=0$
since $M_2=0$. Multiply back by $V$ and take $[\zeta^{\omega_a}]$:
$T_0q^{\alpha_a}W_a$ is integral at all orders. Hence $T_{\rm can}=T_0$.
\end{proof}

\subsection{Principal parts of minimum depth}
Reindex the polar coordinates by $m=\ell-2a$ in component $a$:
\begin{gather*}
 Z(m,n)=m^2-8\ell n,\\
 \mathcal N_\ell=\{(m,n):0<m<\ell,\ m\text{ odd},\ n\in\Z_{\ge0},\ Z(m,n)>0\},
\end{gather*}
Put $\mathcal D_\ell=\{(a,b):1\le a<b,\ ab=\ell\}$; use $Z_\ell$ from the introduction.
For $c\in\Z_{>0}$ put $v_{m,n}=[q^{n-m^2/(8\ell)}]cF^+_{(\ell-m)/2}$.
First restrict to principal parts supported on $\mathcal N_\ell$
(equivalently $q^{\alpha_a}F_a^+\in\C[[q]]$ for all $a$); every lift with
$\beta(F)\le1/24$ has this support.
Use the integer linear map
\begin{equation}
 L_{a,b}(v)=\sum_{\substack{i,j\in\Z_{\ge0}\\bi+aj<\ell\\bi+aj\text{ odd}}}
 (-1)^i v_{bi+aj,ij/2}.
 \label{eq:depth-residues}
\end{equation}
Here $i,j$ have opposite parity and $Z(bi+aj,ij/2)=(bi-aj)^2>0$.

\begin{proposition}[Residue conditions]
\label{prop:depth-residue-conditions}
A vector $v\in\C^{\mathcal N_\ell}$ is the principal part of $cF^+$
for a lift of the fixed shadow if and only if
\begin{equation}
 L_{a,b}(v)=c(a-b)/24\qquad ((a,b)\in\mathcal D_\ell).
 \label{eq:depth-affine}
\end{equation}
The map $L:\Z^{\mathcal N_\ell}\to\Z^{\mathcal D_\ell}$ is surjective.
Thus the affine system admits an integral solution exactly when
$D_{\min}\mid c$, and such a solution can be supported on $Z(m,n)\le Z_\ell$.
The minimum complex pole depth is $Z_\ell/(8\ell)\le1/24$.
\end{proposition}
The complex result is the restriction of \cite[Proposition~10.3 and
Theorem~9.2]{DMZ}; the integral assertion requires the exact coordinates.
\begin{proof}
On the even part of the full type of index $M=2\ell$, let $W_2$ multiply
residues by the class $-1\bmod4$, $1\bmod2\ell$, fixing even residues
and adding $2\ell$ to odd ones. By \eqref{eq:projection-row},
\[
 2\Aproj_\ell^{\mathsf T}\Aproj_\ell=1-W_2,\quad
 \iota=2\Aproj_\ell^{\mathsf T},\quad \pi=\Aproj_\ell,\quad \pi\iota=2I .
\]
These intertwine the dual types as well. Each row corresponds to an
orbit of four residues with opposite signs on the even-symmetric pairs;
the orbit of $\ell$ vanishes in the anti-invariant part.
Thus $\iota$ is an isomorphism of the projected integral lattice onto
the even $W_2=-1$ integral lattice, with inverse $\pi/2$.
On the full integral even lattice $\pi$ is integral.

For the double pole $1/(2\pi iz)^2$ of \cite[(7.4), (9.5)]{DMZ},
the shadow of the completed finite theta-coefficient part is
$\sqrt M\boldsymbol\theta_M/(4\pi)$. Since
$\xi_{3/2}\mathcal G=\sqrt M\Aproj_\ell\boldsymbol\theta_M/(4\pi)$,
$\iota(cF)$ has the shadow of $c(1-W_2)$ applied to that finite part.
Residues are unchanged by weakly holomorphic shifts.

For $(a,b)\in\mathcal D_\ell$ put $g=\gcd(a,b)$, $a=gA$, $b=gB$,
$L'=AB$. For odd $0<m<\ell$ define
$D_{a,b;m}=\sum_{bi+aj=m,\ i,j\in\Z}(-1)^i q^{(bi-aj)^2/(8\ell)}$.
Choose $u\equiv-1\bmod A$, $u\equiv1\bmod B$, $u\equiv1\bmod4$.
Then $u^2\equiv1\pmod{8L'}$. The sum $D_{a,b;m}$ is zero if
$g\nmid m$; otherwise
\begin{equation}
 D_{a,b;m}=\sum_{t\in\Z}(-1)^t q^{(um/g+2L't)^2/(8L')}.
 \label{eq:depth-unary-row}
\end{equation}
Choose an integral solution $(i_0,j_0)$ of $Bi_0+Aj_0=m/g$; all
solutions are $(i_0+At,j_0-Bt)$. For $r=Bi_0-Aj_0$,
\[
 r+um/g=(1+u)Bi_0+(u-1)Aj_0.
\]
The right-hand side is divisible by $AB$ and is congruent to $2i_0\bmod4$.
Since $AB$ is odd, $(r+um/g)/(2L')$ is integral and congruent to
$i_0\bmod2$. Equation~\eqref{eq:depth-unary-row} follows by reversal
and translation of the summation index.
Define the lifted vector $\mathbf U=(U_h)_{h\bmod4\ell}$ by
\[
 U_h=\begin{cases}
 \theta_{2L',uh/g},&g\mid h,\\
 0,&g\nmid h.
 \end{cases}
\]
Since $u^2\equiv1\pmod{8L'}$, multiplication by $u$ preserves the
discriminant form at index $2L'$. The map $U_g$ multiplies the elliptic
variable by $g$. By \eqref{eq:projection-row} and
\eqref{eq:depth-unary-row},
$D_{a,b}=(D_{a,b;\ell-2r})_{1\le r\le d}=-\Aproj_\ell\mathbf U$:
the two even-symmetric pairs in a nonzero row have indices
$um/g$ and $um/g+2L'$ after division by $g$.
The constant term of $D_{a,b}^{\mathsf T}cF^+$ has $n=ij/2$ in each
contributing term. Since $n\ge0$ and $bi+aj=m>0$, we have $i,j\ge0$.
This constant term is therefore $L_{a,b}(v)$.

The residue $R_{a,2b}$ of \cite[\S10.3]{DMZ} pairs with the corresponding
full unary theta vector, using the adjoint of $U_g$ in the noncoprime
case \cite[proof of Proposition~10.3]{DMZ}. Thus
\[
 \CT(\mathbf U^{\mathsf T}\iota(cF)^+)
 =-2\CT(D_{a,b}^{\mathsf T}cF^+)=-2L_{a,b}(v).
\] The permutation $W_2$ exchanges rows $(a,2b)$ and $(2a,b)$.
The cited residue formula gives
$-2L_{a,b}(v)=c((a+2b)/12-(2a+b)/12)$, proving necessity.

For each row choose the unique pair
\begin{equation}
 0\le i<A,\quad0\le j<B,\quad |Bi-Aj|=1,\quad Bi+Aj<AB .
 \label{eq:depth-bezout}
\end{equation}
If $A=1$ take $(0,1)$; otherwise solve $Bi\equiv1\bmod A$ with
$1\le i<A$, $j=(Bi-1)/A$ and choose between this and $(A-i,B-j)$.
Exactly one is below $AB$ (equality is impossible).
The selected coordinate $(m,n)=p(a,b)=(g(Bi+Aj),ij/2)$ has $Z(m,n)=g^2$.
If the coefficient of $v_{m,n}$ in $L_{a_1,b_1}$ is nonzero, then for
some contributing $(i_1,j_1)$,
$Z(m,n)=(b_1i_1-a_1j_1)^2=g^2$, so $g_1=\gcd(a_1,b_1)\mid g$.
When $g_1=g$, the products divided by $g$ are the consecutive integers
$Bi,Aj$ up to order. Each prime-power divisor of $AB$ divides exactly
one of these integers, which determines the factor pair
(also for $0,1$). In particular, in the selected row the contributing pair is unique,
since $B>1$ cannot divide consecutive integers.
The selected matrix is upper triangular in increasing order of $g$,
with diagonal $\pm1$. Hence $L$ is surjective over $\Z$.

By the principal-part obstruction theorem
\cite[Theorem~3.1]{BorcherdsGKZ}, remaining complex obstructions come
from $M_{1/2}(\sigma_\ell)$; zero exponents are absent.
The projected unary-theta spanning theorem
\cite[Lemma~2.1]{BruinierSchwagenscheidt} gives
\[
 \dim M_{1/2}(\sigma_\ell)\le
 \sum_{\substack{g^2\mid\ell\\L'=\ell/g^2>1}}2^{\omega(L')-1}
 =\#\mathcal D_\ell,
\]
where $\omega$ counts distinct primes: the $W_2$ difference pairs the
coprime factorization generators at index $2L'$, and $L'=1$ contributes
zero. The selected matrix has rank $\#\mathcal D_\ell$, so the rows
span all complex obstructions. The image of the weakly holomorphic
principal-part map is therefore exactly $\ker L_\C$ on the prescribed support.
Let $v_0=\pp(cF_0^+)$ in these coordinates, with $F_0$ as in
Theorem~\ref{thm:shadow-minimum}. For a solution $v$ of \eqref{eq:depth-affine},
$v-v_0\in\ker L_\C$, hence $v-v_0=\pp(W)$ for some weakly holomorphic $W$.
The lift $F_0+W/c$ has the required principal part at scale $c$.

The equation for $(1,\ell)$ implies $D_{\min}\mid c$. Conversely, for
$h=\gcd(24,\ell-1)$ every unit modulo $h$ squares to one,
so $ab\equiv1\bmod h$ implies $a\equiv b\bmod h$.
If $D_{\min}\mid c$, all right sides are integral. The selected
submatrix is unimodular, and its columns have $Z(m,n)\le Z_\ell$.
Thus there is an integral solution of pole depth at most $Z_\ell/(8\ell)$. For a row with $g^2=Z_\ell$ the right side is nonzero,
and every contributing coordinate has $Z(m,n)\ge g^2$.
The minimum is therefore $Z_\ell/(8\ell)\le1/24$; allowing other polar
coordinates cannot lower it.
\end{proof}
The same unit triangular evaluations and dimension bound show that
$D_{a,b}$ form a $\Z$-basis of the integral Fourier lattice in
$M_{1/2}(\sigma_\ell)$, not an integral weight-$3/2$ extension result.

\subsection{The integral obstruction}
Let $P_\Z=\Z^{\mathcal N_\ell}$, $K_\Z=\ker(L|_{P_\Z})$, and
\[
 I_\Z=\{\pp(W): W\in M_{3/2}^!(\sigma_\ell^\vee),\quad
 q^{\alpha_a}W_a\in\Z[[q]]\ (1\le a\le d)\},
\]
with principal parts identified with coordinates in $\mathcal N_\ell$.
By the proposition $I_\Z\subseteq K_\Z$. Let $S\le P_\Z$ consist
of vectors supported on $Z(m,n)\le Z_\ell$.
Write $v^0$ for the principal part of $D_{\min}F_0^+$ with $F_0$ the
lift constructed in Theorem~\ref{thm:shadow-minimum}, and $v^*$ for the
unique solution of \eqref{eq:depth-affine} with $c=D_{\min}$ supported
on the selected columns \eqref{eq:depth-bezout}.

\begin{theorem}[Integral obstruction to simultaneous minimization]
\label{thm:integral-depth-obstruction}
The group $\mathscr T_\ell=K_\Z/I_\Z$ is finite. Let $\mathscr B_\ell$
be the image of $K_\Z\cap S$ in $\mathscr T_\ell$.
\begin{enumerate}[label=(\roman*)]
\item For $t\in\Z_{>0}$, a lift with clearing integer $tD_{\min}$ and
cleared principal part $tv^*$ exists exactly when $t[v^0-v^*]=0$
in $\mathscr T_\ell$.
\item The smallest $t$ admitting a lift of minimum depth with clearing
integer $tD_{\min}$ is the order of $[v^0-v^*]$ in
$\mathscr T_\ell/\mathscr B_\ell$.
\item For square-free $\ell$, $\mathscr B_\ell=0$; at clearing integer
$D_{\min}$, $v^*$ is the only possible minimum-depth principal part.
\end{enumerate}
\end{theorem}
\begin{proof}
For $W$ weakly holomorphic and $q^{\alpha_a}W_a\in\C[[q]]$,
$\Phi=\boldsymbol\vartheta^{\mathsf T}W$ is an even weak weight-two,
index-$\ell/2$ Jacobi form. As in Corollary~\ref{cor:canonical-finite-denominator},
the three nonzero half-periods are zeros. With $V=\mathcal A(2z)/\mathcal A(z)$
the formulas
$\psi'=-\mathcal A^2\Phi/V$, $\Phi=-V\psi'/\mathcal A^2$
are mutually inverse between these forms and weak Jacobi forms of
weight zero and index $d$ vanishing at the origin.
The inverse has no poles because $\psi'$ is even.
In the theta decomposition, $W_a=q^{-\alpha_a}[\zeta^{\omega_a}]\Phi$.
Both maps preserve integrality: $\Phi/x$ is integral for integral $W$,
$V/x$ is an integral unit, and an integral $\psi'$ vanishing at the
origin satisfies $\psi'/Y\in\Z[Y][[q]]$.

By \cite[Theorem~3.1 and Corollary~3.3]{GritsenkoWang}, put
$\Xi=\Delta\mathcal A^{12}$, $\Psi_{0,0}=1$ and for $m>0$ use
\[
 [q^0]\Psi_{m,1}=(12+mY)/\gcd(12,m),\qquad
 \Psi_{m,j}=\mathcal A^{2j}F_{2j,m-j}\quad(2\le j\le m),
\]
where $F_{2j,m-j}$ are the integral weak Jacobi forms with constant
$q$-coefficient one of that corollary. Thus $[q^0]\Psi_{m,j}=Y^j$
for $j\ge2$. An integral basis in index $d$ consists of
$\Xi^r\Psi_{d-6r,j}$ for $0\le r\le\lfloor d/6\rfloor$:
if $m=d-6r>0$, take $1\le j\le m$; if $m=0$, take $j=0$.
For $m>0$, put $\psi_0=[q^0]\psi$ for a weight-zero weak Jacobi form
$\psi$ of index $m$. Its constant $q$-coefficient is a polynomial in $Y$
of degree at most $m$ and satisfies $12[Y]\psi_0=m[Y^0]\psi_0$.
For integral $\psi$, the pair $([Y^0]\psi_0,[Y]\psi_0)$ is an integer
multiple of $(12,m)/\gcd(12,m)$. Thus an integral linear combination
of $\Psi_{m,j}$ has constant $q$-coefficient $\psi_0$.
For $m=0$, the constant-term basis is $1$.
The difference lies in the principal ideal $(\Xi)$ by the cited theorem.
The constant-term polynomials are linearly independent, so induction on
the index proves both spanning and independence. Over $\C$ the same
argument uses complex coefficients.
Only $\Psi_{d,1}$ has nonzero value at the origin, since every other
column contains a factor $\mathcal A^2$. The others generate the image
$I_\Z$ of the origin-vanishing lattice and span $\ker L_\C$ over $\C$,
so $I_\Z$ has full rank in $K_\Z$ and the quotient is finite.

All integral principal parts at clearing integer $tD_{\min}$ with
the stipulated support form the coset $tv^0+I_\Z$: differences have
zero shadow and integral coefficients. Conversely, for an integral
weakly holomorphic $W$ with principal part in $I_\Z$,
$F_0+W/(tD_{\min})$ is a lift of the fixed shadow with cleared
principal part $tv^0+\pp(W)$. The coset contains $tv^*$ exactly in
case (i), and meets $S$ exactly when
$t(v^0-v^*)\in I_\Z+(K_\Z\cap S)$. This proves (ii).
For square-free $\ell$, $Z_\ell=1$. The coordinates with $Z=1$
are indexed by the odd representatives of sign pairs of roots
of one modulo $\ell$; there are $\#\mathcal D_\ell$ of them, precisely
the selected columns. On these $L$ is invertible, so $K_\Z\cap S=0$.
\end{proof}

\begin{corollary}[Full even lattice]
\label{cor:depth-full-lattice}
Let $C_{\rm full}$ be the quotient of integral finite negative
principal parts of the full even dual Weil type of index $2\ell$
by principal parts of integral weakly holomorphic weight-$3/2$
forms of that type. The embedding $\iota$ induces
$\mathscr T_\ell\to C_{\rm full}$ with kernel killed by two, hence
injective on odd-primary parts.
\end{corollary}
Indeed, if an integral weakly holomorphic $W$ has principal part
$\iota(v)$, then $\pi W$ is integral and
$\pp(\pi W)=\pi\iota(v)=2v$ on $\mathcal N_\ell$. Hence $2v\in I_\Z$.

\begin{remark}
Without a depth restriction there is also a construction in full
integer index $M$: divide the integral weight-zero weak Jacobi form
of index $M+1$ and value $D_M^{\rm full}=12/\gcd(12,M+1)$ at the
origin \cite[Theorem~3.1(a)]{GritsenkoWang}
by $D_M^{\rm full}\phi_{-2,1}$. In the chamber $|q|<|\zeta|<1$,
both the cleared meromorphic form and the cleared standard
polar Appell--Lerch sum are integral, so the DMZ finite part is
$1/D_M^{\rm full}$-integral. The residue $R_{1,M}=(M+1)/12$ proves
minimality; in the doubled shadow normalization of \cite{LiSch}
the denominator becomes $6/\gcd(6,M+1)$. This does not control optimal
depth or prove all-level vanishing of our obstruction.
\end{remark}

\subsection{Exact finite-range check}
Projection onto the unselected polar coordinates is an isomorphism
$K_\Z\to\Z^{|\mathcal N_\ell|-|\mathcal D_\ell|}$, since the selected
submatrix is unimodular. In these coordinates $I_\Z=K_\Z$ if and only if
the homogeneous image matrix has identity Hermite normal form.
Reduction modulo a prime tests only the corresponding primary part.

To compute the polar columns, for a weight-zero weak Jacobi form
$\psi$ of index $d$ with value $c$ at the origin use
\[
 J=\mathcal A(2z)\psi/\mathcal A(z)^3,\qquad
 H=cx/Y-J=\sum_{r\text{ odd}}H_r(q)\zeta^{r/2}.
\]
As in \eqref{eq:shadow-jacobi},
\[
 H/x=\frac{c-(\mathcal A(2z)/(xy))(\mathcal A(z)/y)^{-3}\psi}{Y}
 \in\Z[Y][[q]]
\]
for integral $\psi$: the numerator vanishes at $Y=0$. Thus $H$ has
Laurent-polynomial $q$-coefficients after pole cancellation.
By the interpolation in the proof of Theorem~\ref{thm:shadow-minimum},
there is a unique $W_\psi\in M_{3/2}^!(\sigma_\ell^\vee)$ with
\[
 \boldsymbol\vartheta^{\mathsf T}W_\psi=cU+J+O(X^{2d}).
\]
Since $PR_k=1+O(q^k)$, the first $d$ Taylor coefficients of $H$
and of $\boldsymbol\vartheta^{\mathsf T}(c\mathcal G^+-W_\psi)$
agree modulo $q^k$. For $c\ne0$, $c\mathcal G^+-W_\psi=cF^+$
with $F=\mathcal G-W_\psi/c$; for $c=0$, the vector is $-W_\psi$.
In $1<|\zeta|<|q|^{-1}$, the elliptic law
$J(q\zeta)=-q^{-\ell/2}\zeta^{-\ell}J(\zeta)$ is
\[
 \begin{aligned}
 c\sum_{\substack{j>0\\j\text{ odd}}}j(q\zeta)^{j/2}-H(q\zeta)
 &=-q^{-\ell/2}\zeta^{-\ell}
 \left(c\sum_{\substack{j>0\\j\text{ odd}}}j\zeta^{-j/2}
 -H(\zeta)\right).
 \end{aligned}
\]
For $r>0$, compare the coefficients of $\zeta^{(r-2\ell)/2}$.
Since $H$ is even,
\[
 H_r=q^{(r-\ell)/2}(c(r-2\ell)_+-H_{r-2\ell})\quad(r>0),\qquad
 H_{-r}=H_r ,
\]
where $(x)_+=\max(x,0)$. Hence $H_\ell=0$, $H_r=O(q^k)$ for $r>2\ell$,
and for $\ell<r<2\ell$, $H_r=-q^{(r-\ell)/2}H_{2\ell-r}$.
These pairs agree with the theta expansion modulo $q^k$. Divide by $x$ and compare the first $d$ coefficients
in $Y$ using Lemma~\ref{lem:dyadic-integral-inverse}; thus
\begin{equation}
 v_{m,n}=[q^n]H_m\qquad ((m,n)\in\mathcal N_\ell).
 \label{eq:depth-polar-laurent}
\end{equation}
For $c=0$, these are the principal-part coordinates of $-W_\psi$.
Only truncation in $q$ at $n\le\lfloor(\ell-2)^2/(8\ell)\rfloor$ is required.

The accompanying files \texttt{direct\_laurent.py},
\texttt{direct\_laurent\_135.csv}, \texttt{independent\_arithmetic.py}
and the README reproduce the calculation. Run
\texttt{python direct\_laurent.py 135} in the \texttt{AUDIT11} directory
(Python 3.12.16, NumPy 2.3.5, SymPy 1.14.0). It constructs the Jacobi basis,
evaluates \eqref{eq:depth-polar-laurent} using full Laurent polynomials,
checks every residue row, deletes selected coordinates, eliminates unit
pivots and checks the remaining Hermite normal form at every level. For the 67 odd levels
$3\le\ell\le135$, there are 9,756 polar coordinates, 108 selected ones
and 9,648 rows and 9,658 columns in total. After 8,395 unit pivots,
the remaining 1,253 rows have identity Hermite normal form at every
level. Thus $\mathscr T_\ell=0$ and both minima are attained
throughout this range; no all-level assertion follows.

\section{Maass--Poincar\'e realization and Rademacher formulas}
\label{sec:rademacher}

\subsection{The negative-seed family}
We use the Niebur-type family \cite{Niebur1973,Niebur1974,Fay} and
$\Delta_\kappa=-\xi_{2-\kappa}\xi_\kappa$. For $y\ne0$ set
\begin{align}
 \mathcal M_{\kappa,s}(y)&=|y|^{-\kappa/2}
 M_{\kappa\operatorname{sgn}(y)/2,s-1/2}(|y|),
 \label{rad:eq:Whittaker-M}\\
 \mathcal W_{\kappa,s}(y)&=|y|^{-\kappa/2}
 W_{\kappa\operatorname{sgn}(y)/2,s-1/2}(|y|).
 \label{rad:eq:Whittaker-W}
\end{align}
These are holomorphic in $s$ for $\Re(s)>0$ \cite[Section~13.14]{DLMF}.
Set $\widetilde Z=\widetilde S^2$,
$\widetilde\Gamma_\infty=\langle\widetilde T,\widetilde Z^2\rangle$.
The weight-$3/2$ slash action is trivial on $\widetilde Z$ since
$\sigma_\ell^\vee(\widetilde Z)=iI_d$. For $\mu\in\Z-\alpha_a$, $\mu<0$,
the seed
$\mathcal M_{a,\mu}^{\rm seed}(\tau,s)=\mathcal M_{3/2,s}(4\pi\mu v)
e(\mu u)\mathbf e_a^\vee$ is $\widetilde\Gamma_\infty$-invariant. For
$\Re(s)>1$ put
\begin{equation}
 \mathbb P_{\ell;a,\mu}^{\rm abs}(\tau,s)=\frac12
 \sum_{\widetilde\gamma\in\widetilde\Gamma_\infty\backslash\Mp}
 (\mathcal M_{a,\mu}^{\rm seed}|_{3/2,\sigma_\ell^\vee}\widetilde\gamma)(\tau,s).
 \label{rad:eq:Poincare-family}
\end{equation}
The factor $1/2$ removes the two central copies. After multiplication
by $v^{3/4}$, unitarity and the small-argument Whittaker expansion bound
the small-height terms by $O(\Im(\gamma\tau)^{\Re(s)})$ on compact
$s,\tau$-sets. The Eisenstein majorant gives normal convergence.
The Whittaker equation gives
\begin{equation}
 \Delta_{3/2}\mathbb P_{\ell;a,\mu}^{\rm abs}
 =\Lambda_{\rm sp}(s)\mathbb P_{\ell;a,\mu}^{\rm abs},\quad
 \Lambda_{\rm sp}(s)=(s-3/4)(1/4-s).
 \label{rad:eq:eigenvalue}
\end{equation}
At $s_0=3/4$ the seed is
$\mathcal M_{a,\mu}^{\rm seed}(\tau,3/4)=q^\mu\mathbf e_a^\vee$.

\subsection{The harmonic specialization}
Let $\mathcal H_\ell^{(3/2)}=L^2_{3/2}(\sigma_\ell^\vee)$ with the
Petersson norm of Section~\ref{sec:foundations}, denoting its product by
$\langle\cdot,\cdot\rangle_{3/2}$.
Use the Friedrichs Laplacian $\Delta_{3/2,F}$ and its resolvent
$\mathcal R_\Delta(z)=(\Delta_{3/2,F}-z)^{-1}$.
Choose smooth $\chi(v)$ equal to zero for $v\le1$ and one for $v\ge2$;
set $\mathcal M^{\rm cut}=\chi(v)\mathcal M^{\rm seed}$ and
\begin{align}
 \mathbb A_{\ell;a,\mu}(\tau,s)&=\frac12
 \sum_{\widetilde\gamma\in\widetilde\Gamma_\infty\backslash\Mp}
 (\mathcal M_{a,\mu}^{\rm cut}|_{3/2,\sigma_\ell^\vee}\widetilde\gamma)(\tau,s),
 \label{rad:eq:cutoff-Poincare}\\
 \mathcal S_{\ell;a,\mu}^{\rm cut}(\tau,s)
 &=(\Delta_{3/2}-\Lambda_{\rm sp}(s))\mathbb A_{\ell;a,\mu}(\tau,s).
 \label{rad:eq:compact-source}
\end{align}
Use $\Omega_\ell$ in \eqref{ps:eq:spectral-half-plane}.

\begin{lemma}[Cutoff source]
\label{rad:lem:cutoff-source}
The sum \eqref{rad:eq:cutoff-Poincare} is locally finite and holomorphic
on $\Omega_\ell$. On $\mathfrak F$ it equals
$\chi(v)\mathcal M_{a,\mu}^{\rm seed}(\tau,s)$ and its source is a
quotient-compact smooth holomorphic family satisfying
\begin{equation}
 \langle\mathcal S_{\ell;a,\mu}^{\rm cut}(\cdot,s),H\rangle_{3/2}=0
 \quad(H\in S_{3/2}(\sigma_\ell^\vee)).
 \label{rad:eq:source-orthogonality}
\end{equation}
\end{lemma}
\begin{proof}
Only finitely many cosets have $\Im(\gamma\tau)>1$ on a compact set.
For $\tau\in\mathfrak F$ and $c_\gamma\ne0$,
$\Im(\gamma\tau)\le1$, using $|c_\gamma\tau+d_\gamma|\ge1$ for $v\le1$
and $\ge v$ otherwise. Only central copies contribute.
The source consists of cutoff commutators supported on $1<v<2$.
Both model and source have horizontal frequency $\mu<0$; for any
cusp frequency $r>0$ in component $a$, $\mu-r$ is a nonzero integer.
Integration over a full strip gives orthogonality and also zero
for every truncated pairing of the model with $H$.
\end{proof}

For $s\in\Omega_\ell$ with $\Lambda_{\rm sp}(s)$ in the resolvent set, define
\begin{equation}
 \mathbb P_{\ell;a,\mu}(\tau,s)=\mathbb A_{\ell;a,\mu}(\tau,s)
 -\mathcal R_\Delta(\Lambda_{\rm sp}(s))\mathcal S_{\ell;a,\mu}^{\rm cut}(\tau,s).
 \label{rad:eq:resolvent-continuation}
\end{equation}
Appendix~\ref{app:friedrichs-continuation} establishes meromorphy on
$\Omega_\ell$ and agreement with \eqref{rad:eq:Poincare-family} on
$\Re(s)>1$. Hence the continuation is independent of $\chi$.
The resolvent correction, not the full family, is $L^2$ away from poles.
\begin{theorem}[Harmonic endpoint]
\label{rad:thm:endpoint-existence}
The family \eqref{rad:eq:resolvent-continuation} is holomorphic at $3/4$,
and $\mathbb P_{\ell;a,\mu}(\tau)=\mathbb P_{\ell;a,\mu}(\tau,3/4)$
belongs to $H_{3/2}^+(\sigma_\ell^\vee)$ with
$\pp(\mathbb P_{\ell;a,\mu}^+)=q^\mu\mathbf e_a^\vee$.
\end{theorem}
The proof is in Appendix~\ref{app:friedrichs-continuation}.

\subsection{The polar sum and cusp adjustment}
Define
\begin{equation}
 \mathbf G_\ell^{\mathrm P}=\sum_{(a,m)\in\mathcal S_\ell^{\rm pol}}
 c_{\ell,a}(m)\mathbb P_{\ell;a,m-\alpha_a},\qquad
 \mathcal R_\ell(b,\nu)=c_{\mathbf G_\ell^{\mathrm P}}^+(b,\nu).
 \label{rad:eq:Poincare-normalization}
\end{equation}
\begin{theorem}[Poincar\'e realization]
\label{rad:thm:spectral-realization}
\label{rad:thm:GJ-exact-coefficients}
The form $\mathbf G_\ell^{\mathrm P}\in H_{3/2}^+(\sigma_\ell^\vee)$
has principal part $\Pcan_\ell$ and shadow $-\boldsymbol\Theta_\ell$.
For $\nu\in\Z-\alpha_b$, $\nu>0$,
\begin{equation}
 \begin{split}
 \mathcal R_\ell(b,\nu)={}&-4\pi^2 i\sqrt{2/\ell}
 \sum_{(a,m)\in\mathcal S_\ell^{\rm pol}}g^1_{\ell,a}(m)
 \left(\frac{\nu}{\alpha_a-m}\right)^{1/4}\\
 &\qquad\times\mathcal B_{\ell;a,m-\alpha_a;b,\nu}(3/4),
 \end{split}
 \label{rad:eq:GJ-exact-coefficient}
\end{equation}
where $\mathcal B$ is the series \eqref{ps:eq:spectral-KB-series} in
increasing positive modulus. For fixed $b,\nu$, truncation at $c\le C$
has error $O_{\ell,b,\nu}(C^{-\varepsilon_\ell})$.
Moreover $\mathbf C_\ell=\mathbf G_\ell^{\mathrm A}-\mathbf G_\ell^{\mathrm P}$
is cuspidal and given by Proposition~\ref{thm:finite-cusp-calibration}.
\end{theorem}
Indeed Theorem~\ref{rad:thm:endpoint-existence} and
Proposition~\ref{thm:finite-cusp-calibration} give the principal part,
shadow and cusp difference. Sum \eqref{rad:eq:single-seed-real-formula}
against the polar coefficients; this finite sum preserves the tail bound.

\begin{corollary}[Calibrated Rademacher formula]
\label{cor:fully-calibrated-coefficients}
Define
\[
 \mathbf U_{\ell;n,r}=\mathcal I_\ell(0,\ldots,0,\Phi_{2n+2,r},0,\ldots,0),
 \qquad 0\le n<d,\quad 1\le r\le b_n,
\]
with the nonzero entry in slot $n$ (numbered from zero).
For all $\nu\in\Z-\alpha_b$,
\begin{equation}
 c_{\mathbf G_\ell^{\mathrm A}}^+(b,\nu)
 =\mathcal R_\ell(b,\nu)+2\pi i\sum_{n<d}\sum_{r=1}^{b_n}
 \epsilon_{n,r}(\mathbf G_\ell^{\mathrm P})[q^\nu](\mathbf U_{\ell;n,r})_b.
 \label{eq:fully-calibrated-Rademacher}
\end{equation}
Besides the principal part, only
$\mathcal R_\ell(a,m-\alpha_a)$ with $\alpha_a<m\le B_\ell$, $m\in\Z$,
are required for the correction, independently of the target.
Truncation of the target (if $\nu>0$) and these auxiliary coefficients
at $c\le C$ has error $O_{\ell,b,\nu}(C^{-\varepsilon_\ell})$.
\end{corollary}
This follows by Proposition~\ref{thm:finite-cusp-calibration}, linearity
of $\mathcal I_\ell$ and the fixed-index tail bound.
The individual vectors $\mathbf U_{\ell;n,r}$ need not be cuspidal,
but their combination in \eqref{eq:fully-calibrated-Rademacher} is.
No minimal observation set, effective uniform cutoff, general cusp
vanishing or evaluation in terms of $L$-values is asserted.

\subsection{Orthogonality and certified calibration}
Write $\mathcal S_\ell=S_{3/2}(\sigma_\ell^\vee)$,
$\mathfrak F_Y=\mathfrak F\cap\{v\le Y\}$ and
$\mathcal A_\ell^{\rm cut}$ for the linear combination of the cutoff
models at $s=3/4$ with the polar coefficients in \eqref{rad:eq:Poincare-normalization}.
On $\mathfrak F$, $\mathcal A_\ell^{\rm cut}=\chi(v)\Pcan_\ell$.
\begin{proposition}[Cutoff-relative projection]
\label{prop:cutoff-orthogonal-projection}
For $h\in\mathcal S_\ell$, the limit
\[
 \langle F,h\rangle_{\rm reg}
 =\lim_{Y\to\infty}\int_{\mathfrak F_Y}F^{\mathsf T}\bar h\,v^{-1/2}du\,dv
\]
exists for $F=\mathbf G_\ell^{\mathrm A},\mathbf G_\ell^{\mathrm P}$, and
\begin{align}
 \langle\mathbf G_\ell^{\mathrm P},h\rangle_{\rm reg}&=0,\quad
 \mathbf C_\ell=\operatorname{proj}_{\mathcal S_\ell}
 (\mathbf G_\ell^{\mathrm A}-\mathcal A_\ell^{\rm cut}),
 \label{eq:cutoff-orthogonal-projection}\\
 \langle\mathbf C_\ell,h\rangle_{3/2}
 &=\langle\mathbf G_\ell^{\mathrm A},h\rangle_{\rm reg}.
 \label{eq:regularized-projection-pairing}
\end{align}
The difference inside the projection is in $L^2$, not necessarily
its two summands.
\end{proposition}
\begin{proof}
By Lemma~\ref{rad:lem:cutoff-source}, every truncated pairing of the cutoff
model with a cusp form vanishes. By \eqref{rad:eq:resolvent-continuation}
at $3/4$, $E=\mathbf G_\ell^{\mathrm P}-\mathcal A_\ell^{\rm cut}
\in L^2\cap\mathcal S_\ell^\perp$. Cauchy--Schwarz proves the first
regularized pairing. The difference
$\mathbf G_\ell^{\mathrm A}-\mathcal A_\ell^{\rm cut}=\mathbf C_\ell+E$
also lies in $L^2$, and the remaining identities follow.
\end{proof}
For related regularized products see \cite{BringmannDiamantisEhlen}.
The proof applies to a unitary weight-$3/2$ type with negative seeds
in nontrivial $\widetilde T$-eigenspaces whenever cutoff--resolvent
existence and exact principal parts have been proved; it concerns
this realization, not an arbitrary lift.

\begin{theorem}[Certified fixed-parameter calibration]
\label{thm:certified-fixed-parameter-calibration}
For fixed $k$ there is a basis $(\mathbf U_i)_{i=1}^t$ of $\mathcal S_\ell$
with $\sqrt{\ell/2}\,q^{\alpha_a}U_{i,a}\in\Q[[q]]$ for all $a,i$.
Write
$\mathbf C_\ell/(2\pi i\sqrt{2/\ell})=\sum_{i=1}^t x_i\mathbf U_i$.
For any prescribed accuracy the explicit input \eqref{eq:intro-modified-input}
gives a finite algorithm for certified rational intervals for
$\Re x_i,\Im x_i$, without an effective Kloosterman-tail constant.
No uniform complexity bound in $k$ or precision is asserted.
\end{theorem}
\begin{proof}
By \cite[Theorem~6.8, equation~(6.10)]{JinJoKRTI}, the inverse images of
the Miller basis span the weakly holomorphic vectors with
$q^{\alpha_a}U_a\in q\C[[q]]$ for every $a$.
Their normalized coefficients are rational. Since $\alpha_a\notin\Z$,
cuspidality is precisely the finite system $[q^m](\sqrt{\ell/2}\,q^{\alpha_a}U_a)=0$ for $1\le m\le\lfloor\alpha_a\rfloor$.
This rational linear system has a rational basis of solutions.
By the projection formula, $Gx=b$, where
\[
 G_{ij}=(\mathbf U_j,\mathbf U_i)_{3/2},\qquad
 b_i=\langle\mathbf G_\ell^{\mathrm A},\mathbf U_i\rangle_{\rm reg}/
 (2\pi i\sqrt{2/\ell}).
\]
For $|q|\le R<1$, $|P|\ge e^{-R/(1-R)^2}$ by the product.
The determinant and adjugate give effective inverse-frame bounds.
Geometric Lambert expansions, Eisenstein series and Gaussian tails
of theta and Eichler series bound all fixed derivatives on compact
truncations (Cauchy estimates on larger disks for holomorphic factors).
Parametrize $\mathfrak F_Y$ by
$v=(1-t)\sqrt{1-u^2}+tY$, $|u|\le1/2$, $0\le t\le1$, with Jacobian
$Y-\sqrt{1-u^2}$; derivative bounds justify rational interval quadrature.
Above $Y\ge2$, horizontal integration removes all polar and
negative-frequency terms against cusp forms. Cauchy bounds at
$0<v_0<Y$ bound the diagonal terms for $m>\alpha_a$ by
$C e^{-4\pi(m-\alpha_a)(v-v_0)}$ with computable $C$. The integrated
geometric tail is at most
\[
 \frac{dC e^{-4\pi\delta_\ell(Y-v_0)}}{4\pi\delta_\ell\sqrt Y
 (1-e^{-4\pi(Y-v_0)})}.
\]
The same estimates give certified intervals for the Gram entries and $b$.
Since $G$ is positive definite, a sufficiently accurate rational
complex approximation $R$ to $G^{-1}$ satisfies
$\|I-RG\|_\infty<1$. The Neumann series then provides certified bounds
for $G^{-1}$. If $\mathcal S_\ell=0$, there is no cusp correction to compute.
\end{proof}

\subsection{Finite arithmetic data}
\begin{corollary}
\label{cor:finite-coefficient-module}
For fixed $\ell$ all normalized Poincar\'e coefficients $p_{\ell,b}(m)$
lie in an additive module
\begin{equation}
 \mathfrak D_\ell^{-1}\left(\Z+
 \sum_{a=1}^d\sum_{m=0}^{B_\ell}\Z p_{\ell,a}(m)\right),\quad
 \mathfrak D_\ell\in\Z_{>0}.
 \label{eq:finite-coefficient-module}
\end{equation}
Their field is generated over $\Q$ by the indicated finite set.
If those generators belong to a number field, all coefficients belong
to it with bounded denominators in its ring of integers.
\end{corollary}
\begin{proof}
By \eqref{eq:finite-calibration-data}, each $\epsilon_{n,r}$ is rational
affine-linear in these normalized Poincar\'e coefficients: the theta
and lift factors $\sqrt{\ell/2}$ and $\sqrt{2/\ell}$ cancel.
The normalized coefficients of the finitely many $\mathbf U_{\ell;n,r}$
have bounded denominators by the inverse-frame property, as does
$\mathbf g_\ell$ by \cite[Corollary~5.4]{JinJoKRTI}.
Normalize \eqref{eq:fully-calibrated-Rademacher} and solve for $p$:
\[
 p_{\ell,a}(m)=g_{\ell,a}(m)-\sum_{n<d}\sum_{r=1}^{b_n}
 \epsilon_{n,r}(\mathbf G_\ell^{\mathrm P})\sqrt{\ell/2}
 [q^{m-\alpha_a}](\mathbf U_{\ell;n,r})_a .
\]
Clear the fixed denominators to get \eqref{eq:finite-coefficient-module}.
The field and number-field assertions follow immediately.
\end{proof}

\section{Moment formulas}
\label{sec:moments}
With $\beta_j=[X^{2j}](2\sinh(X/2)/X)e^{-\ell E_2X^2/24}$,
\cite[Corollary~2.1]{JinJoKRTI} gives
\begin{equation}
 \frac{\mu_{2j,k}(q)}{(2j)!}
 =P^{-1}\left(\beta_j+\sum_{n=0}^{j-1}\beta_{j-1-n}T_{\ell,n}\right)
 \qquad(j\ge0).
 \label{rad:eq:direct-moment-convolution}
\end{equation}
Use \eqref{eq:normalized-canonical-decomposition} with the scalar
recurrence of \cite[Theorem~6.4]{JinJoKRTI} (initial $d$ zeros)
and the calibrated formula \eqref{eq:fully-calibrated-Rademacher}.
Because the opposite theta and lift shifts cancel and Serre derivatives
preserve orders, the coefficient at $q^N$ uses $g_{\ell,a}(m)$ only
for $0\le m\le N$. Thus each moment value is rational affine-linear in
$p_{\ell,a}(m)$, $0\le m\le\max\{N,B_\ell\}$, by finite calibration.
The case $j=0$ gives $P^{-1}$; $j=1$ gives
\begin{equation}
 \mu_{2,k}(N)=2[q^N](T_{\ell,0}/P)-(\ell-1)p(N)/12
 +2\ell\sum_{m=1}^N\sigma_1(m)p(N-m).
 \label{rad:eq:second-k-rank-moment}
\end{equation}
For $k\ge3$, \cite[Proposition~2.2]{JinJoKRTI} gives Rausch's logarithmic
coordinates \cite{Rausch}. For $k=2$, the identities
\cite[Corollary~13]{AndrewsDurfee} and
\cite[Corollary~1.2]{BringmannMahlburgRhoades} give the number of
$(r+1)$-marked Durfee symbols ($r,N\ge1$):
\[
 D_{r+1}(N)=\frac1{(2r)!}\sum_{j=1}^r
 \left([x^j]\prod_{h=0}^{r-1}(x-h^2)\right)\mu_{2j,2}(N).
\]
The first scalar contribution is to $\mu_{2k,k}(q)$ and equals
$(2k)!a_{k-1,\ell}^{\mathrm A}/P$ since $\beta_0=1$;
its constant term is nonzero by \cite[Theorem~5.5]{JinJoKRTI}.
For $k=2$, $a_{1,3}^{\mathrm A}=-29E_4/2880$
\cite[Section~6.2]{JinJoKRTI}, so the scalar contribution to
$D_3(N)=(\mu_{4,2}(N)-\mu_{2,2}(N))/24$ is
$-29[q^N](E_4/P)/2880$.

\begin{corollary}[The smallest-parts formula]
\label{rad:cor:ell3-Rademacher-identity}
\label{rad:cor:two-marked-Durfee}
For $\ell=3$, the cusp correction vanishes. Write
\begin{equation}
 (\mathbf G_3^{\mathrm A})^+
 =-\frac{\pi i}6\sqrt{2/3}\,q^{-1/24}\sum_{n\ge0}A(n)q^n,\qquad A(0)=1 .
 \label{rad:eq:ell3-qexp}
\end{equation}
For $n\ge1$ the convergent series is
\begin{equation}
 \begin{split}A(n)={}&-2\pi(24n-1)^{1/4}
 \sum_{c\ge1}\frac{\mathcal S_3^{\rm proj}(1,-1/24;1,n-1/24;c)}c\\
 &\qquad\times I_{1/2}\!\left(\frac{\pi\sqrt{24n-1}}{6c}\right).\end{split}
 \label{rad:eq:ell3-exact}
\end{equation}
With $\operatorname{spt}(n)$ the total number of occurrences of smallest
parts over partitions of $n$ ($\operatorname{spt}(0)=0$),
\begin{align}
 D_2(n)&=(A(n)-p(n))/12+3\sum_{m=1}^n\sigma_1(m)p(n-m),\\
 A(n)&=(1-24n)p(n)-12\operatorname{spt}(n).
 \label{rad:eq:two-marked-Durfee}
\end{align}
\end{corollary}
\begin{proof}
Multiplication by $\eta$ sends the dual cusp space into $M_2=0$
since $\boldsymbol\Theta_3=-i\eta$. Put $\alpha_1=1/24$ and
$g^1_{3,1}(0)=-1/12$ in \eqref{rad:eq:GJ-exact-coefficient}.
The first zero correction gives $A(n)=12[q^n](T_{3,0}/P)$.
In \eqref{rad:eq:second-k-rank-moment} use $D_2=\mu_{2,2}/2$,
$D_2(n)=np(n)-\operatorname{spt}(n)$
\cite[Theorem~3]{AndrewsSpt} and $\sum_{m=1}^n\sigma_1(m)p(n-m)=np(n)$.
This gives the asserted identities. From \eqref{rad:eq:ell3-qexp}
and \eqref{pp:eq:G-q}, $g_{3,1}(n)=-A(n)/12$ with $A(n)\in\Z$ and
$A(0)=1$, so the minimum valuation is $-2=-e_3$ at $n=0$.
For general admissible input the same follows by
Theorem~\ref{thm:dyadic-input-independence}.

For $c>0$ the eta multiplier
$\psi(\widetilde\gamma)=e((a_\gamma+d_\gamma)/(24c)-s(d_\gamma,c)/2-1/8)$
gives $\mathcal S_3^{\rm proj}(1,-1/24;1,n-1/24;c)=\overline{A_c(n)}=A_c(n)$,
where $A_c(n)=\sum_{\delta\,(c)^\times}e(s(\delta,c)/2-n\delta/c)$
and $s(d,c)$ is the Dedekind sum: the projected phase is
$e(n\delta/c-s(\delta,c)/2)$, and reflection gives reality.
The $I_{3/2}$ terms in $-(24n-1)p(n)-12\operatorname{spt}(n)$ from
\cite[(1.1) and Theorem~1]{AhlgrenAndersen} cancel, recovering exactly
\eqref{rad:eq:ell3-exact}.
\end{proof}

\appendix
\section{Resolvent continuation}
\label{app:friedrichs-continuation}
Let $\mathcal D_c$ be the smooth automorphic vectors with quotient-compact
support. We use the absence of zero frequencies in the projected dual type.

\begin{proposition}[Laplacian realization]
\label{rad:prop:compact-resolvent}
\label{rad:lem:maximal-domain}
\label{rad:lem:L2-kernel}
The weight-$3/2$ Laplacian on $\mathcal H_\ell^{(3/2)}$ is essentially
self-adjoint on $\mathcal D_c$; its closure is the Friedrichs operator
$\Delta_{3/2,F}$, of compact resolvent, with
$\ker\Delta_{3/2,F}=S_{3/2}(\sigma_\ell^\vee)$.
If $G,F\in\mathcal H_\ell^{(3/2)}$ satisfy $(\Delta_{3/2}-z)G=F$
distributionally, then $G$ belongs to the operator domain and the
identity holds there.
\end{proposition}
\begin{proof}
The unitary map $UF=v^{3/4}F$ conjugates the operator to
\begin{equation}
 U\Delta_{3/2}U^{-1}=\nabla^*\nabla-3/4,\quad
 \nabla_u=\partial_u-3i/(4v),\quad \nabla_v=\partial_v.
 \label{rad:eq:conjugated-Laplacian}
\end{equation}
The connection is equivariant since $\gamma^*(du/v)=du/v+2d\arg(c\tau+d)$,
whose extra term cancels the log derivative of
$\exp(3i\arg(c\tau+d)/2)$.
On a finite torsion-free normal cover this is a Hermitian connection
Laplacian on a complete hyperbolic metric, essentially self-adjoint
by \cite[Corollary~2.10]{BMS}. Essential self-adjointness on the orbifold
follows from the bounded shift and deck averaging of core approximants.
The adjoint of the core operator is its maximal distributional realization.
By essential self-adjointness this is the closure of the core operator.
Integration by parts on the core and closure give the form identity
\begin{equation}
 \mathfrak q_\Delta[F]=\|\xi_{3/2}F\|_{1/2}^2
 \quad(F\in\operatorname{Dom}(\mathfrak q_\Delta)),
 \label{rad:eq:kernel-Green-identity}
\end{equation}
since the images of form-convergent core sequences are Cauchy with
distributional limit $\xi_{3/2}F$. Hence the operator is nonnegative,
with holomorphic kernel, cuspidal by the $L^2$ and frequency conditions.
Conversely cusp forms are distributional $L^2$ zero modes.

For $f=UF$ the shifted form $\mathfrak q_C$ of
$U\Delta_{3/2}U^{-1}+C$, $C>3/4$, is on the core
\[
 \mathfrak q_C[f]=\int_{\mathfrak F}
 \bigl(\|\partial_v f\|^2+\|(-i\partial_u-3/(4v))f\|^2
 +(C-3/4)v^{-2}\|f\|^2\bigr)du\,dv .
\]
It controls local $H^1$. For large $v$,
$|2\pi(n-\alpha_a)-3/(4v)|\ge\pi\delta_\ell$ for every $a,n$.
Parseval on the original representation gives for large $Y$,
\begin{equation}
 \int_{v>Y}|f|^2d\mu\le(\pi\delta_\ell Y)^{-2}\mathfrak q_C[f].
 \label{rad:eq:uniform-cusp-tail}
\end{equation}
By density this holds on the closed form domain; Rellich compactness
on the truncated quotient \cite{AdamsFournier} gives compact embedding
of the closed form domain, hence compact resolvent.
\end{proof}
By elliptic regularity \cite[Chapter~XVII, Section~17.1]{HormanderIII},
the compact-source resolvent corrections are meromorphic also in
$C^\infty_{\rm loc}$, including fixed-height Fourier projections.

\begin{proposition}[Agreement on absolute convergence]
\label{rad:prop:resolvent-agreement}
The family \eqref{rad:eq:resolvent-continuation} is meromorphic on
$\Omega_\ell$ and equals $\mathbb P^{\rm abs}_{\ell;a,\mu}$ for $\Re(s)>1$.
\end{proposition}
Compact resolvent gives meromorphy. For real $s>1$ use
$G_s=\mathbb P^{\rm abs}-\mathbb A$. The small-argument bound after $U$
is $\ll\sum_\gamma\mathbf1_{\Im(\gamma\tau)\le2}\Im(\gamma\tau)^s$,
which is $O(v^{1-s})$ in the cusp by
$\sum_{d\in\Z}((cu+d)^2+c^2v^2)^{-s}\ll_s(cv)^{1-2s}$.
Hence $G_s\in L^2$; also $\mathcal S^{\rm cut}_{\ell;a,\mu}\in L^2$.
By Proposition~\ref{rad:prop:compact-resolvent},
$G_s\in\operatorname{Dom}(\Delta_{3/2,F})$ and
\[
 (\Delta_{3/2,F}-\Lambda_{\rm sp}(s))G_s
 =-\mathcal S^{\rm cut}_{\ell;a,\mu}.
\]
Since $\Lambda_{\rm sp}(s)<0$, we have
$G_s=-\mathcal R_\Delta(\Lambda_{\rm sp}(s))\mathcal S^{\rm cut}_{\ell;a,\mu}$.
The meromorphic identity theorem gives agreement on $\Re(s)>1$.

\begin{proof}[Proof of Theorem~\ref{rad:thm:endpoint-existence}]
The residue of $\mathcal R_\Delta(z)$ at zero is
$-\operatorname{pr}_{S_{3/2}(\sigma_\ell^\vee)}$.
By \eqref{rad:eq:source-orthogonality}, the resolvent correction is
holomorphic at $s=3/4$. There the harmonic value has cutoff term
$q^\mu\mathbf e_a^\vee$ in the cusp and a smooth $L^2$ correction
harmonic there. By \eqref{eq:cusp-frequency-gap} there is no
zero frequency. For $r\ne0$, the radial harmonic solutions
are $e^{-2\pi rv}$ and $e^{-2\pi rv}\int_{v_0}^v t^{-3/2}e^{4\pi rt}dt$.
Square integrability retains only $q^r$ for $r>0$ and
$\Gamma(-1/2,4\pi|r|v)q^r$ for $r<0$. For the latter, with $t=|r|$,
\[
 \Gamma(-1/2,4\pi tv)e^{2\pi tv}
 =(4\pi t)^{-1/2}e^{-2\pi tv}\int_0^\infty(v+x)^{-3/2}e^{-4\pi tx}dx .
\]
Thus relative to the values at fixed height $v_0>2$, both branches
are bounded by $e^{-2\pi|r|(v-v_0)}$; differentiation introduces at most
$O(|r|+1)$. Smooth horizontal data at $v_0$ have rapidly decaying
coefficients, and the gap gives uniform exponential decay also for
first derivatives. The only polar term is the seed.
The holomorphic branches lie in $\ker\xi_{3/2}$.
By harmonicity the image under $\xi_{3/2}$ is holomorphic, and it has
only positive frequencies. The shadow is therefore cuspidal and the
harmonic value belongs to $H_{3/2}^+(\sigma_\ell^\vee)$.
\end{proof}
These operator-domain, compactness and endpoint arguments extend to
any finite-dimensional unitary metaplectic type with compatible central
character and no $\widetilde T$-fixed vectors, without finite image.
This does not extend the Weil compression or arithmetic power saving.

\section{Kloosterman estimates and Fourier transform}
\label{sec:kloosterman-cancellation}
\subsection{Weil compression}
For $c\ge1$, $\delta\in(\Z/c\Z)^\times$, choose representatives
$\delta,\delta^*$ in $[0,c)$ with $\delta\delta^*\equiv1\bmod c$
(both zero for $c=1$). Fix the principal metaplectic section
\[
 \gamma_{c,\delta}=\begin{pmatrix}\delta^*&(\delta^*\delta-1)/c\\c&\delta\end{pmatrix},
 \qquad \widetilde\gamma_{c,\delta}=(\gamma_{c,\delta},\sqrt{c\tau+\delta}).
\]
For $\rho=\sigma_\ell^\vee$ or $\rho_M^\vee$ set
\begin{equation}
 K_\rho(a,\mu;b,\nu;c)=
 \sum_{\delta\,(c)^\times}e((\mu\delta^*+\nu\delta)/c)
 (\rho(\widetilde\gamma_{c,\delta})^{-1})_{b,a}.
 \label{ps:eq:compressed-Kloosterman-definition}
\end{equation}
Here $a,b$ are seed and target indices; $\mu\in\Z-\alpha_a$ and
$\nu\in\Z-\alpha_b$ for the projected type. For the full type write
$(a,b)=(h,r)$ with indices modulo $2M$, requiring
$\mu+h^2/(4M),\nu+r^2/(4M)\in\Z$.
For the support of row $\mathbf a_a$ put
$\varepsilon_a(h)=2(\Aproj_\ell)_{a,h}\in\{1,-1\}$; the squares on
that support satisfy $h^2/(4M)\equiv\alpha_a\bmod1$.

\begin{proposition}[Kloosterman compression and phase]
\label{ps:thm:exact-Kloosterman-compression}
For allowed indices and positive $c$,
\begin{equation}
 K_{\sigma_\ell^\vee}(a,\mu;b,\nu;c)
 =\tfrac14\sum_{h,r}\varepsilon_a(h)\varepsilon_b(r)
 K_{\rho_M^\vee}(h,\mu;r,\nu;c),
 \label{ps:eq:exact-Kloosterman-compression}
\end{equation}
where $h,r$ range over the supports of $\mathbf a_a,\mathbf a_b$.
The sum $\mathcal S_\ell^{\rm proj}(a,\mu;b,\nu;c)=e(1/8)K_{\sigma_\ell^\vee}$
is real and equals the signed combination of at most sixteen
positive rank-one lattice sums in \eqref{ps:eq:phase-normalized-compression}
below.
\end{proposition}
\begin{proof}
The compression follows from \eqref{ps:eq:dual-representation-compression}.
For $\rho=\sigma_\ell^\vee$ and $R=\operatorname{diag}(1,-1)$, it follows
from the generator matrices that
$\rho(R\gamma R,\overline{\phi(-\bar\tau)})=\overline{\rho(\gamma,\phi)}$.
As $\rho(\widetilde Z)=iI$, the principal lift of $-R\gamma R$ has
inverse matrix $-i\,\overline{\rho(\widetilde\gamma)^{-1}}$.
Under $(\delta^*,\delta)\mapsto(-\delta^*,-\delta)$ the exponential
is conjugated. Reduction modulo $c>1$ contributes the factor
$e(\mu+\nu+\alpha_a+\alpha_b)=1$ (for $c=1$ the lift is $\widetilde S$).
Hence $K_\rho=-i\overline{K_\rho}$ and the phase normalization is real.

For the positive lattice $L_\ell=(\Z,4\ell xy)$ of discriminant
$D_\ell=4\ell$, its discriminant form is $q_{L_\ell}(h)=h^2/(8\ell)\bmod\Z$.
Set $m_\mu=-8\ell\mu$, $m_\nu=-8\ell\nu$. They satisfy
$m_\mu/(2D_\ell)\in\Z+q_{L_\ell}(h)$ and
$m_\nu/(2D_\ell)\in\Z+q_{L_\ell}(r)$ on the supports.
At spectral weight $1/2$ the sum of
\cite[Section~4.1]{AndersenAnderson} is, for $c>0$,
\[
 S^+_{h,r}(m,n;c)=e(-1/8)\sum_{\delta\,(c)^\times}
 \overline{\rho_{M;h,r}(\widetilde\gamma_{c,\delta})}
 e((m\delta^*+n\delta)/(2D_\ell c)).
\]
Unitarity gives $(\rho_M^\vee(\widetilde\gamma)^{-1})_{r,h}
=\rho_{M;h,r}(\widetilde\gamma)$, hence
$e(1/8)K_{\rho_M^\vee}(h,\mu;r,\nu;c)=
\overline{S^+_{h,r}(m_\mu,m_\nu;c)}$. Thus
\begin{equation}
 \mathcal S_\ell^{\rm proj}=\tfrac14\sum_{h,r}
 \varepsilon_a(h)\varepsilon_b(r)\overline{S^+_{h,r}(m_\mu,m_\nu;c)} .
 \label{ps:eq:phase-normalized-compression}
\end{equation}
Reality and their negative-modulus conjugation convention give
\begin{equation}
 \sum_{1\le c\le T}\frac{\mathcal S_\ell^{\rm proj}}c
 =\tfrac18\sum_{h,r}\varepsilon_a(h)\varepsilon_b(r)
 \sum_{0<|c|\le T}\frac{S^+_{h,r}(m_\mu,m_\nu;c)}{|c|}.
 \label{ps:eq:symmetric-sum-conversion}
\end{equation}
In particular the Fourier phase is $e(-3/8)K_{\sigma_\ell^\vee}=
-\mathcal S_\ell^{\rm proj}$.
\end{proof}

\subsection{Power saving and convergence}
An individual square-root bound gives only $O(c^{-1+\varepsilon})$
for each summand at order $1/2$. We instead use the fixed-index
spectral method \cite{GoldfeldSarnak,AndersenAnderson}.
\begin{theorem}[Kloosterman--Bessel series]
\label{ps:thm:compressed-power-saving}
\label{ps:thm:holomorphic-Bessel-series}
For odd $\ell\ge3$ there is $0<\varepsilon_\ell\le1/12$, depending only
on $\ell$, such that for fixed allowed $\mu<0<\nu$,
\begin{equation}
 A(T):=\sum_{1\le c\le T}\mathcal S_\ell^{\rm proj}(a,\mu;b,\nu;c)/c
 =O_{\ell,a,b,\mu,\nu}(T^{1/2-\varepsilon_\ell}).
 \label{ps:eq:compressed-power-saving}
\end{equation}
With $\Lambda_{\mu,\nu}=4\pi\sqrt{|\mu|\nu}$, the series
\begin{equation}
 \mathcal B_{\ell;a,\mu;b,\nu}(s)
 =\sum_{c\ge1}\frac{\mathcal S_\ell^{\rm proj}(a,\mu;b,\nu;c)}c
 I_{2s-1}(\Lambda_{\mu,\nu}/c)
 \label{ps:eq:spectral-KB-series}
\end{equation}
converges locally uniformly on
\begin{equation}
 \Omega_\ell=\{s\in\C:\Re(s)>3/4-\varepsilon_\ell/2\}.
 \label{ps:eq:spectral-half-plane}
\end{equation}
For compact $\mathcal K\subset\Omega_\ell$ and
$s_*=\inf_{\mathcal K}\Re(s)$, its tail after $c\le C$ is
$O_{\mathcal K,\ell,a,b,\mu,\nu}(C^{3/2-2s_*-\varepsilon_\ell})$.
In particular at $s=3/4$ the Bessel order is $1/2$ and the tail is
$O_{\ell,a,b,\mu,\nu}(C^{-\varepsilon_\ell})$.
All sums are in increasing positive modulus, without an assertion
of absolute convergence or unrestricted rearrangement.
\end{theorem}
\begin{proof}
By unitarity, $|S^+_{h,r}(m,n;c)|\le|c|$, so the growth exponent
$B=\limsup_{c\to\infty}\log|S^+_{h,r}(m,n;c)|/\log c\le1$
($\log0=-\infty$) in \cite[Theorem~5.1]{AndersenAnderson}.
If $B\le0$, then $|S^+_{h,r}(m,n;c)|\ll_\eta c^\eta$ for every $\eta>0$.
The required estimate follows with $\eta=1/12$ after division by $c$ and summation.
For $0<B\le1$ apply their Theorem~5.1 (arXiv:2509.02777v1)
with parameter $1/12$: error $O(T^{5/12})$ and exceptional terms
$T^{2s_j-1}$, with $1/2<s_j\le3/4$ by (5.4).
At $s_j=3/4$ the eigenfunctions are holomorphic or antiholomorphic
cusp forms, as explained before their Corollary~5.2; the coefficient
products in (5.9) vanish since $m_\mu>0>m_\nu$.
For the fixed lattice there are only finitely many exceptional parameters
$s_j>1/2$ in the cited spectral estimate. The remaining exponents are
strictly below $1/2$ with gaps depending only on the lattice. Choose $\varepsilon_\ell\le1/12$ below these
gaps and use \eqref{ps:eq:symmetric-sum-conversion}.
The general estimate, not their Corollary~5.2, is needed for arbitrary
allowed indices (no fundamental-discriminant or coprimality assumption).

For $x\ge1$, the Bessel power series on the positive-real branch
\cite[(10.25.2)]{DLMF} gives, uniformly for $s\in\mathcal K$,
$b_s(x)=I_{2s-1}(\Lambda_{\mu,\nu}/x)=O(x^{1-2s_*})$ and
$b_s'(x)=O(x^{-2s_*})$. Abel summation gives the tail
$-A(C)b_s(C)-\int_C^\infty A(x)b_s'(x)dx$.
The upper boundary vanishes since $3/2-2s_*-\varepsilon_\ell<0$;
both terms have the asserted bound. Each summand is entire in $s$,
so the limit is holomorphic. The constants are for fixed indices;
no uniform numerical truncation bound is asserted.
\end{proof}

\subsection{Positive-index Fourier transform}
For allowed $\nu$, the projection of a smooth automorphic family $F$
onto component $b$ and frequency $\nu$ at fixed height is
$\int_0^1 F_b(u+iv,s)e(-\nu u)du$, a periodic integrand by the
$\widetilde T$-law. The Fourier term includes the factor $e(\nu u)$.
Before the harmonic endpoint this is a fixed-height Fourier projection,
not a holomorphic $q$-coefficient.

\begin{theorem}[Whittaker transform and Rademacher coefficient]
\label{rad:prop:Whittaker-transform}
\label{rad:thm:single-seed-positive-coefficient}
Fix allowed $\mu<0<\nu$. For $\Re(s)>1$ the $\nu$-th Fourier term of
component $b$ of $\mathbb P_{\ell;a,\mu}^{\rm abs}$ is
\begin{equation}
 -2\pi(\nu/|\mu|)^{1/4}\frac{\Gamma(2s)}{\Gamma(s+3/4)}
 \mathcal W_{3/2,s}(4\pi\nu v)\mathcal B_{\ell;a,\mu;b,\nu}(s)e(\nu u).
 \label{rad:eq:positive-Fourier-general-s}
\end{equation}
At $s=3/4$ the coefficient of $q^\nu\mathbf e_b^\vee$ in
$\mathbb P_{\ell;a,\mu}^+$ is
\begin{equation}
 c^{\rm P}_{a,\mu;b,\nu}=-2\pi(\nu/|\mu|)^{1/4}
 \mathcal B_{\ell;a,\mu;b,\nu}(3/4)
 \label{rad:eq:single-seed-real-formula}
\end{equation}
with tail $O_{\ell,a,b,\mu,\nu}(C^{-\varepsilon_\ell})$.
\end{theorem}
\begin{proof}
Unfold for $\Re(s)>1$ as in the scalar transform
\cite{Garthwaite,JKK,BringmannOno}. The translate $\gamma T^j$ has
factor $e(j(\nu+\alpha_b))=1$; the central factor leaves one copy per
lower row. For $x=u+\delta/c$, $\gamma\tau=\delta^*/c-1/(c^2(x+iv))$,
giving precisely the phase and inverse entry $(b,a)$ in
\eqref{ps:eq:compressed-Kloosterman-definition}.
The scalar Fourier integral on the principal branch is
\[
 \int_\R(c(x+iv))^{-3/2}
 \mathcal M_{3/2,s}\!\left(
 \frac{4\pi\mu v}{c^2|x+iv|^2}\right)
 e\!\left(-\frac{\mu x}{c^2|x+iv|^2}-\nu x\right)dx .
\]
Put $p=v-ix$, $h=2\pi|\mu|/c^2$, $\omega=2\pi\nu$,
$A=s+3/4$, $B=s-3/4$. Its integrand is
\[
 \begin{aligned}
 &e^{-3\pi i/4}c^{-3/2}(2hv)^B\,p^{-A}\bar p^{-B}e^{-h/\bar p}\\
 &\hspace{3em}\times {}_1F_1(A;2s;h/p+h/\bar p)e^{-i\omega x}.
 \end{aligned}
\]
See also \cite[Lemma~3.7]{JKK} and \cite{JKKcorr} for the sign.
For $\Re(s)>1$ both $\Re(A)$ and $\Re(B)$ are positive.
Kummer's beta integral gives the last two factors' coefficients
$(A)_j(B)_kh^{j+k}(-1)^k/((2s)_{j+k}j!k!)$ in $p^{-j}\bar p^{-k}$;
since $|p|\ge v$, the absolute sum is $O(|p|^{-2\Re(s)})$ with the
first factors, justifying termwise integration. Fourier inversion of
the Laplace densities yields
\[
 \int_\R\frac{e^{-i\omega x}\,dx}{p^{A+j}\bar p^{B+k}}
 =\frac{2\pi e^{-\omega v}}{\Gamma(A+j)\Gamma(B+k)}
 \int_0^\infty e^{-2vr}(r+\omega)^{A+j-1}r^{B+k-1}dr .
\]
At fixed $j+k=N$ the binomial sum is $((r+\omega)-r)^N=\omega^N$,
giving $\vphantom{F}{}_0F_1(;2s;h\omega)$. The remaining integral is
$\omega^{2s-1}\Gamma(B)U(B,2s,2\omega v)$. Restoring the factor and using
\cite[Sections~10.25, 13.4 and 13.14]{DLMF} gives
\[
 \frac{2\pi e(-3/8)}c(\nu/|\mu|)^{1/4}
 \frac{\Gamma(2s)}{\Gamma(s+3/4)}
 I_{2s-1}(4\pi\sqrt{|\mu|\nu}/c)\mathcal W_{3/2,s}(4\pi\nu v).
\]
Since $e(-3/8)K_{\sigma_\ell^\vee}=-\mathcal S_\ell^{\rm proj}$ this
proves \eqref{rad:eq:positive-Fourier-general-s}.
By Proposition~\ref{rad:prop:resolvent-agreement} the continued Fourier
projection is meromorphic; the coefficient expression is holomorphic
on $\Omega_\ell$ by Theorem~\ref{ps:thm:holomorphic-Bessel-series}
and the Whittaker formula.
The identity theorem permits $s=3/4$, where the gamma ratio is one
and $\mathcal W_{3/2,3/4}(4\pi\nu v)=e^{-2\pi\nu v}$.
Use the tail estimate in Theorem~\ref{ps:thm:holomorphic-Bessel-series}.
\end{proof}

\section*{Acknowledgments}

The first author was supported by the National Research Foundation of Korea
(NRF) grant funded by the Korea government (MSIT)
(No.~RS-2026-25601245).

\end{document}